\documentclass[12pt]{article}
\usepackage[top=2.4cm, bottom=2.4cm, left=2.5cm, right=2.5cm] {geometry}

\usepackage{amsmath,amssymb,theorem,color}
\numberwithin{equation}{section} 
\usepackage{amssymb}
\usepackage{amsmath}
\usepackage{graphicx}
\usepackage{amsfonts}%
\usepackage{amsmath,amssymb,theorem}

\newtheorem{theorem}{Theorem}[section]
\newtheorem{lemma}[theorem]{Lemma}

\newtheorem{corollary}[theorem]{Corollary}
\newtheorem{definition}[theorem]{Definition}
\newtheorem{remark}[theorem]{\indent \rm {\it Remark}}
\newtheorem{example}[theorem]{\indent \rm {\it Example}}

\def\QEDopen{{\setlength{\fboxsep}{0pt}\setlength{\fboxrule}{0.2pt}\fbox{\rule[0pt]{0pt}{1.3ex}\rule[0pt]{1.3ex}{0pt}}}}
\def\QED{\QEDopen}

\newcounter{enumctr}

\newcommand{\tn}[1]{{\left\vert\kern-0.25ex\left\vert\kern-0.25ex\left\vert #1 
		\right\vert\kern-0.25ex\right\vert\kern-0.25ex\right\vert}}

\begin{document}	

\title{Spread relation for slowly moving hypersurfaces and growth of holomorphic curves into projective varieties with radially distributed targets}

\author{
Si Duc Quang\thanks{Department of Mathematics, School of Mathematics and Computation Science, Hanoi National University of Education, Cau Giay, Hanoi, Vietnam, {\it E-mail: quangsd@hnue.edu.vn}}\; and  Nguyen Thi Nhung \thanks{Department of Mathematics, Thang Long University, Dinh Cong, Hanoi, Vietnam, {\it E-mail: nhungnt@thanglong.edu.vn}}}

\date{}
\maketitle

\begin{abstract}
In this paper, we give a spread relation for holomorphic curves from $\mathbb C$ into a projective space and
slowly moving hypersurfaces. The hypersurfaces are slow only outside a set of finite measure.
As an application, we study the growth of holomorphic curves from $\mathbb C$ into a projective
variety with a deficient slowly moving hypersurface and an arbitrary family of radially
distributed ones. Some consequences are given, and examples show that the
bound is sharp and some assumptions cannot be omitted.
\end{abstract}



\def\thefootnote{\empty}


\section{Introduction}\label{sec:intro}

Let $h$ be a meromorphic function on $\mathbb C$. We use the standard notation of Nevanlinna theory, in particular, $T(r,h)$ is the Nevanlinna characteristic
of $h$, $\mu$ is the lower order of $h$, and $\delta(c,h)$ is the Nevanlinna deficiency of
$c\in\mathbb C\cup\{\infty\}$. Assume that $\mu<\infty$, and let $\{r_m\}$ be a sequence of
P\'olya peaks of order $\mu$ of $T(r,h)$. P\'olya peaks in this form were introduced by Edrei
\cite{Edrei65}; see Definition~\ref{def:Polya}. Let $c$ be a deficient value of $h$, i.e.,
$\delta:=\delta(c,h)>0$. For a positive function $\Lambda(r)$ with $\Lambda(r)=o(T(r,h))$ as
$r\to\infty$, put
\[
  E_\Lambda(r,c)=\{\theta\in(-\pi,\pi]:\ |h(re^{i\theta})-c|<e^{-\Lambda(r)}\}\quad(c\ne\infty),\]
  \[
  E_\Lambda(r,\infty)=\{\theta\in(-\pi,\pi]:\ |h(re^{i\theta})|>e^{\Lambda(r)}\}.
\]
The \emph{spread relation} is the inequality
\begin{equation}\label{eq:spreadclassic}
  \liminf_{m\to\infty}\operatorname{meas}E_\Lambda(r_m,c)\ \ge\
  \min\Big\{2\pi,\ \frac4\mu\arcsin\sqrt{\frac\delta2}\Big\}.
\end{equation}
In 1965, Edrei \cite{Edrei65, Edrei67} proved \eqref{eq:spreadclassic} when its right-hand side equals
$2\pi$, and conjectured it in the case $\Lambda(r)=\log r$. In 1973, Baernstein \cite{Baernstein73} proved \eqref{eq:spreadclassic} for every
positive function $\Lambda(r)=o(T(r,h))$, and noted that the bound is best possible.

For holomorphic curves, Niino \cite{Niino77, Niino85} proved the spread relation for fixed hyperplanes in 1977
and then for moving hyperplanes in 1985. Recently, Phuong and An \cite
{PhuongAn25} proved it for fixed hypersurfaces. In these results, the P\'olya
peaks have order equal to the lower order. The spread relation of
Niino is stated for fixed hyperplanes and P\'olya peaks of arbitrary order by Zheng \cite{Zheng15} in 2015.

We first fix some notation. Let $f:\mathbb C\to\mathbb P^N(\mathbb C)$ be a holomorphic
curve with a reduced representation $\tilde f=(f_0,\dots,f_N)$, and let $Q$ be a moving
hypersurface of degree $d$ with $Q(\tilde f)\not\equiv0$. Moving hypersurfaces, their
characteristic functions $T_Q$ and the deficiency $\delta_f(Q)$ are recalled in
Section~\ref{sec:prelim}. Let $v_d(x)=(x^I)_{I\in\mathcal T_d}$ be the Veronese map of
degree $d$, and put
\[
  \psi_{Q,f}(z)=\log\frac{\|v_d(\tilde f(z))\|\,\|Q(z)\|}{|Q(z)(\tilde f(z))|}.
\]
By the Cauchy--Schwarz inequality, $\psi_{Q,f}\ge0$, and $\psi_{Q,f}=+\infty$ exactly at the
zeros of $Q(\tilde f)$. Moreover, $\psi_{Q,f}$ does not depend on the choice of the reduced
representations of $f$ and $Q$. For a positive function $\Lambda(r)$, put
\[
  E_\Lambda(r,Q)=\{\theta\in(-\pi,\pi]:\ \psi_{Q,f}(re^{i\theta})>\Lambda(r)\}.
\]

A fixed hyperplane $H$ with a reduced representation $\tilde{a}=(a_0,\dots,a_N)$ is the moving
hypersurface of degree $1$ given by $H(x)=a_0x_0+\cdots+a_Nx_N$. Thus
$H(\tilde f)=a_0f_0+\cdots+a_Nf_N$. Since $v_1(x)=x$, we have
\[
  \psi_{H,f}=\log\frac{\|\tilde f\|\,\|\tilde a\|}{|H(\tilde f)|},
\]
which is the Weil function of $f$ with respect to $H$. In this notation, the result of Zheng
is stated as follows.

\medskip\noindent
{\bf Theorem A} (see \cite[Lemma~4.1]{Zheng15}). {\it Let $f:\mathbb C\to\mathbb P^N(\mathbb C)$
be a holomorphic curve, and let $H$ be a hyperplane with $H(\tilde f)\not\equiv0$ and
$\delta:=\delta_f(H)>0$. Then for any sequence $\{r_m\}$ of P\'olya peaks of order
$\sigma>0$ of $T_f$ and any positive function $\Lambda(r)$ with $\Lambda(r)=o(T_f(r))$ as
$r\to\infty$, we have
\[
  \liminf_{m\to\infty}\operatorname{meas}E_\Lambda(r_m,H)\ \ge\
  \min\Big\{2\pi,\ \frac4\sigma\arcsin\sqrt{\frac\delta2}\Big\}.
\]}

In Theorem~A and in \cite{Niino77,PhuongAn25}, the targets are fixed, while in \cite{Niino85}
the hyperplanes are moving and satisfy $T_H(r)=o(T_f(r))$ as $r\to\infty$. In this paper, we
extend Theorem~A, keeping P\'olya peaks of arbitrary order, to moving hypersurfaces $Q$ that
are slow only outside a set of finite Lebesgue measure, i.e., $T_Q(r)=o(T_f(r))$ as
$r\to\infty$ outside such a set. To deal with this situation, we prove
Lemma~\ref{lem:peaks}, which shows that P\'olya peaks remain P\'olya peaks after adding a
term that is small outside a set of finite measure. Our first result is the following.

\begin{theorem}\label{thm:spread}
Let $f$ and $Q$ be as above. Assume that $\lambda(f)>0$,
$\|\ T_Q(r)=o(T_f(r))$ and $\delta:=\delta_f(Q)>0$. Let $\{r_m\}$ be a sequence of P\'olya
peaks of order $\sigma\in(0,\infty)$ of $T_f$, and let $\Lambda(r)$ be a positive function
with $\Lambda(r)=o(T_f(r))$ as $r\to\infty$. Then
\[
  \liminf_{m\to\infty}\operatorname{meas}E_\Lambda(r_m,Q)\ \ge\
  \min\Big\{2\pi,\ \frac4\sigma\arcsin\sqrt{\frac\delta2}\Big\}.
\]
\end{theorem}

We apply Theorem~\ref{thm:spread} to the growth of holomorphic curves with radially distributed
slowly moving hypersurfaces. Nevanlinna theory for meromorphic functions on an angular domain
$\Omega_{\alpha,\beta}=\{z:\alpha<\arg z<\beta\}$ has been developed by many authors; see, for
example, \cite{Tsuji59,HaymanYang82,DrasinHayman84}. One of its applications is the study of the
growth of meromorphic functions with radially distributed values. Results of this type go back
to Edrei \cite{Edrei55}; see also \cite{Zheng04,Zheng10}.

To state the corresponding results for holomorphic curves, we use ray systems. Consider $p$
pairs of real numbers $\{\alpha_j,\beta_j\}$ such that
\[
  \alpha_1<\beta_1\le\alpha_2<\beta_2\le\cdots\le\alpha_p<\beta_p\le\alpha_1+2\pi,
  \qquad \alpha_{p+1}:=\alpha_1+2\pi .
\]
We denote by $D=D(\alpha_1,\beta_1,\dots,\alpha_p,\beta_p)$ the ray system consisting of the
rays $\arg z=\alpha_j$ and $\arg z=\beta_j$ $(1\le j\le p)$, and put
\[
  \omega_j=\frac\pi{\beta_j-\alpha_j}\quad(1\le j\le p),\qquad
  \omega(D)=\max_{1\le j\le p}\omega_j .
\]
The numbers $\alpha_{j+1}-\beta_j$ $(1\le j\le p)$ are called the gaps of $D$.

Zheng \cite{Zheng15} developed the value distribution theory of holomorphic curves on angular
domains. Using Theorem~A and the second main theorem on angular domains, he proved the
following result.

\medskip\noindent
{\bf Theorem B} (see \cite[Theorem~4.2]{Zheng15}). {\it Let
$f:\mathbb C\to\mathbb P^N(\mathbb C)$ be a holomorphic curve of finite lower order $\tau$,
with a reduced representation $(f_0,\dots,f_N)$. Assume that $f$ is $m$-nondegenerate, i.e.,
$f_0,\dots,f_N$ span a vector space of dimension $m+1$ over $\mathbb C$. Let
$H,H_0,\dots,H_q$, $q=2N-m$, be $q+2$ fixed hyperplanes in general position, and assume that
$\delta:=\delta_f(H)>0$. Let $D=D(\alpha_1,\beta_1,\dots,\alpha_p,\beta_p)$ be a ray system
such that
\[
  \sum_{j=1}^p(\alpha_{j+1}-\beta_j)<\frac4\sigma\arcsin\sqrt{\frac\delta2},\qquad
  \sigma=\max\{\omega(D),\tau\},
\]
and
\[
  \sum_{k=0}^qN_{\alpha_j,\beta_j,f}(r,H_k)=o(T_f(r))\quad(r\to\infty,\ 1\le j\le p).
\]
Then $\lambda(f)\le\omega(D)$.}

\medskip
In 2023, Quang \cite{QBMS} gave a second main theorem on angular domains for holomorphic
curves into a projective variety and arbitrary families of moving hypersurfaces. There, the
number of hypersurfaces is measured by the distributive constant introduced in
\cite{QuangJGA}. He also extended Theorem~B to slowly moving
hyperplanes \cite{QGrowth}.

As an application of Theorem~\ref{thm:spread}, we extend Theorem~B to holomorphic curves into a
projective variety and arbitrary families of slowly moving hypersurfaces. For this, we combine
Theorem~\ref{thm:spread} with the second main theorem on angular domains of \cite{QBMS}. The
notions used in Theorem~\ref{thm:main}, such as generic points, the hypersurfaces $P(z)^*$,
the counting functions $N^{[1]}_{\alpha,\beta,f}$, the field $\mathcal K_{\mathcal Q}$,
algebraic nondegeneracy and the distributive constant $\Delta_{\mathcal Q,V}$, are defined in
Section~\ref{sec:prelim}. Our main result is the following.

\begin{theorem}\label{thm:main}
Let $V\subset\mathbb{P}^N(\mathbb{C})$ be an irreducible projective variety of
dimension $n$, and let $f:\mathbb{C}\to V$ be a nonconstant holomorphic curve of finite
lower order $\tau$. Let $\mathcal{Q}=\{Q,Q_0,\dots,Q_q\}$ be a family of moving hypersurfaces in
$\mathbb{P}^N(\mathbb{C})$ such that, for all $P\in\mathcal Q$, $V\not\subset P(z)^*$ for
generic $z$ and $P$ is slow with respect to $f$, i.e.
\[
  \big\|\ T_{P}(r)=o\big(T_f(r)\big)\qquad\text{for all } P\in\mathcal{Q},
\]
and let $\Delta_{\mathcal{Q},V}$ be the distributive constant of $\mathcal{Q}$
with respect to $V$. Assume that $f$ is algebraically nondegenerate over
$\mathcal{K}_{\mathcal{Q}}$ such that
\(
  q+1\ \ge\ \Delta_{\mathcal{Q},V}\,(n+1),
\)
and 
\(
  \delta:=\delta_f(Q)>0.
\)

Let $D=D(\alpha_1,\beta_1,\dots,\alpha_p,\beta_p)$ be a ray system such that
\[
  \sum_{j=1}^{p}(\alpha_{j+1}-\beta_j)<\frac{4}{\sigma}\arcsin\sqrt{\frac{\delta}{2}},
  \qquad \sigma=\max\{\omega(D),\tau\},
\]
and
\[
  \sum_{k=0}^{q}N^{[1]}_{\alpha_j,\beta_j,f}(r,Q_k)=o\big(T_f(r)\big)
  \qquad (1\le j\le p).
\]
Then $\lambda(f)\le\omega(D)$.
\end{theorem}

\begin{remark}\label{rem:main}
(a) Let $V=\mathbb{P}^N(\mathbb{C})$, so that $n=N$. If $\mathcal{Q}$ consists of hyperplanes
in general position, then $\Delta_{\mathcal{Q},V}=1$, and the condition
$q+1\ge\Delta_{\mathcal{Q},V}(n+1)$ means that $\mathcal{Q}$ contains at least $N+2$
hyperplanes, as in Theorem~B with $m=N$. Theorem~\ref{thm:main} does not contain
Theorem~B: even for $m=N$, algebraic nondegeneracy is stronger than linear nondegeneracy. On
the other hand, in Theorem~\ref{thm:main} the targets may be moving hypersurfaces, and the
zeros are counted without multiplicities.

(b) Suppose that all assumptions of Theorem~\ref{thm:main} hold except $\delta_f(Q)>0$ and
the condition on $\sum_j(\alpha_{j+1}-\beta_j)$, and that $\lambda(f)>\omega(D)$. Put
$\sigma=\max\{\omega(D),\tau\}$. If $\delta_f(Q)>0$, then
\[
  \arcsin\sqrt{\frac{\delta_f(Q)}2}\le\frac\sigma4\sum_{j=1}^p(\alpha_{j+1}-\beta_j).
\]
In particular, if all gaps are zero, then $\delta_f(Q)\le0$.
\end{remark}

We give some consequences of Theorem~\ref{thm:main}. A family $\mathcal Q$ of moving
hypersurfaces is said to be in $l$-subgeneral position with respect to $V$ $(l\ge n)$ if,
for any $l+1$ distinct elements $P_0,\dots,P_l$ of $\mathcal Q$,
$V\cap P_0(z)^*\cap\dots\cap P_l(z)^*=\varnothing$ for generic $z$. If $l=n$, we say that
$\mathcal Q$ is in general position with respect to $V$.

\begin{corollary}\label{cor:subgeneral}
Let $V$, $f$, $\mathcal Q=\{Q,Q_0,\dots,Q_q\}$ and $D$ be as in Theorem~\ref{thm:main},
except that the condition $q+1\ge\Delta_{\mathcal Q,V}(n+1)$ is replaced by the following
one: $\mathcal Q$ is in $l$-subgeneral position with respect to $V$ and
$q+1\ge(l-n+1)(n+1)$. Then $\lambda(f)\le\omega(D)$. In particular, the conclusion holds if
$q=n$ and $Q,Q_0,\dots,Q_n$ are in general position with respect to $V$.
\end{corollary}

\begin{corollary}\label{cor:rays}
Let $V$, $f$ and $\mathcal Q=\{Q,Q_0,\dots,Q_q\}$ satisfy the assumptions of
Theorem~\ref{thm:main} on $f$ and $\mathcal Q$. Let
$\theta_1<\theta_2<\dots<\theta_p<\theta_1+2\pi$ and $\theta_{p+1}=\theta_1+2\pi$. Assume
that all zeros of $Q_0(\tilde f),\dots,Q_q(\tilde f)$, except finitely many, lie on the
rays $\arg z=\theta_j$ $(1\le j\le p)$. Then
\[
  \lambda(f)\le\frac{\pi}{\min_{1\le j\le p}(\theta_{j+1}-\theta_j)} .
\]
\end{corollary}

For meromorphic functions, a bound of this form is due to Edrei \cite[Theorem~1]{Edrei55}.
There, all but finitely many zeros and poles of a meromorphic function $h$ and $1$-points of
$h^{(k)}$, for some $k\ge0$, lie on the rays, and
$\delta(0,h)+\delta(1,h^{(k)})+\delta(\infty,h)>0$. In Corollary~\ref{cor:rays}, only the
zeros of $Q_0(\tilde f),\dots,Q_q(\tilde f)$ are assumed to lie on the rays; no assumption is
made on the zeros of $Q(\tilde f)$. On the other hand, $f$ is assumed to have finite lower
order.

\begin{corollary}\label{cor:sector}
Let $V$, $f$ and $\mathcal Q=\{Q,Q_0,\dots,Q_q\}$ satisfy the assumptions of
Theorem~\ref{thm:main} on $f$ and $\mathcal Q$. Assume that $\tau>1/2$ and
$\delta:=\delta_f(Q)>0$, and put
\[
  w_0=\max\Big\{\frac{\pi}{2\tau},\ \pi-\frac2\tau\arcsin\sqrt{\frac\delta2}\Big\}.
\]
Let $\theta_0\in\mathbb R$ and $w_0<w<\pi$. Then at least one of the functions
$Q_0(\tilde f),\dots,Q_q(\tilde f)$ has infinitely many zeros in
$\Omega_{\theta_0-w,\theta_0+w}$.
\end{corollary}

For meromorphic functions, results of this type are given by Mut\=o \cite{Muto76}. For
holomorphic curves and fixed hyperplanes, see Niino \cite[Theorems~2 and~3]{Niino77}, where
$\tau\ge1$, or $1/2<\tau<1$ and $\delta=1$.

The paper is organized as follows. Section~\ref{sec:prelim} recalls notation and results on
moving hypersurfaces and on Nevanlinna theory on angular domains. In
Section~\ref{sec:spread} we prove Lemma~\ref{lem:peaks} and Theorem~\ref{thm:spread}, and
deduce Theorem~\ref{thm:TW}. Section~\ref{sec:smt} contains the second main theorem on
angular domains for moving hypersurfaces and two estimates of the proximity and counting
functions. In Section~\ref{sec:proofs} we compare angular characteristics with Cartan
characteristics at strong P\'olya peaks, prove Theorem~\ref{thm:main} and the corollaries,
and give examples.
\section{Preliminaries}\label{sec:prelim}

\subsection*{Holomorphic curves and moving hypersurfaces}

Let $f:\mathbb C\to\mathbb P^N(\mathbb C)$ be a holomorphic curve with a reduced
representation $\tilde f=(f_0,\dots,f_N)$, i.e. $f_0,\dots,f_N$ are holomorphic functions
without common zeros. Put $\|\tilde f\|=(|f_0|^2+\cdots+|f_N|^2)^{1/2}$. The
characteristic function of $f$ is defined by
\[
  T_f(r)=\frac1{2\pi}\int_0^{2\pi}\log\|\tilde f(re^{i\theta})\|\,d\theta-\log\|\tilde f(0)\|.
\]
It does not depend on the choice of the reduced representation of $f$. The order and the
lower order of $f$ are defined by
\[
  \lambda(f)=\limsup_{r\to\infty}\frac{\log T_f(r)}{\log r},\qquad
  \tau(f)=\liminf_{r\to\infty}\frac{\log T_f(r)}{\log r}.
\]
The notation ``$\|\ P$'' means that the assertion $P$ holds for all $r\in[1,+\infty)$
outside a set of finite Lebesgue measure. An assertion is said to hold for generic points
$z\in\mathbb C$ if it holds for all $z$ outside a discrete subset of $\mathbb C$.

For a positive integer $d$, we set
\[
  \mathcal T_d=\{I=(i_0,\dots,i_N)\in\mathbb N_0^{N+1}:\ i_0+\cdots+i_N=d\}
\]
and $x^I=x_0^{i_0}\cdots x_N^{i_N}$ for $I\in\mathcal T_d$. A moving hypersurface of degree
$d$ in $\mathbb P^N(\mathbb C)$ is a homogeneous polynomial
\[
  Q(z)(x)=\sum_{I\in\mathcal T_d}a_I(z)x^I,
\]
where the $a_I$ $(I\in\mathcal T_d)$ are holomorphic functions without common zeros. We put
$\|Q\|=(\sum_I|a_I|^2)^{1/2}$ and, for $z\in\mathbb C$,
$Q(z)^*=\{(x_0:\cdots:x_N)\in\mathbb P^N(\mathbb C):Q(z)(x)=0\}$. We regard $Q$ as the
holomorphic map $(a_I)_{I\in\mathcal T_d}:\mathbb C\to\mathbb P^M(\mathbb C)$,
$M=\binom{N+d}{N}-1$, and denote by $T_Q$ its characteristic function. The moving
hypersurface $Q$ is said to be slow with respect to $f$ if
\[
  \|\ T_Q(r)=o(T_f(r)).
\]

Recall that $v_d:\mathbb C^{N+1}\to\mathbb C^{M+1}$, $v_d(x)=(x^I)_{I\in\mathcal T_d}$, is the
Veronese map of degree $d$. By the multinomial formula,
$\|x\|^{2d}=\sum_{I\in\mathcal T_d}\frac{d!}{i_0!\cdots i_N!}|x^I|^2$. Since all coefficients
lie in $[1,c_{N,d}^2]$, we get
\begin{equation}\label{eq:veronese}
  \|v_d(x)\|\le\|x\|^d\le c_{N,d}\,\|v_d(x)\|,\qquad
  c_{N,d}=\Big(\max_{I\in\mathcal T_d}\frac{d!}{i_0!\cdots i_N!}\Big)^{1/2}.
\end{equation}
Since $Q(z)(x)=\sum_{I}a_I(z)x^I$, the Cauchy--Schwarz inequality gives
\begin{equation}\label{eq:CS}
  |Q(z)(x)|\le\|Q(z)\|\,\|v_d(x)\|\qquad(x\in\mathbb C^{N+1}).
\end{equation}

Assume that $Q(\tilde f)\not\equiv0$. Then $Q(\tilde f)=\sum_Ia_I\tilde f^I$ is an holomorphic
function, and its divisor of zeros $\nu_{Q(\tilde f)}$ does not depend on the choice of the
reduced representations. Let $n(t)=\sum_{|z|\le t}\nu_{Q(\tilde f)}(z)$. The counting
function and the deficiency of $f$ with respect to $Q$ are defined by
\[
  N_f(r,Q)=\int_0^r\frac{n(t)-n(0)}t\,dt+n(0)\log r,\qquad
  \delta_f(Q)=1-\limsup_{r\to\infty}\frac{N_f(r,Q)}{d\,T_f(r)} .
\]

Let $\mathcal Q=\{Q_1,\dots,Q_q\}$ be a family of moving hypersurfaces, where $Q_j$ has
degree $d_j$ and
\[
  Q_j(z)(x)=\sum_{I\in\mathcal T_{d_j}}a_{jI}(z)x^I\qquad(1\le j\le q).
\] We denote by $\mathcal M$ the field of all
meromorphic functions on $\mathbb C$, and by $\mathcal K_{\mathcal Q}$ the smallest subfield
of $\mathcal M$ which contains $\mathbb C$ and all $a_{jI}/a_{jJ}$ with $a_{jJ}\not\equiv0$.
We denote by $\mathcal C_{\mathcal Q}$ the set of all nonnegative functions of the form
\[
  h=\frac{|u_1|+\cdots+|u_k|}{|v_1|+\cdots+|v_l|},\qquad k,l\in\mathbb N,\ 
  u_i,v_i\in\mathcal K_{\mathcal Q}\setminus\{0\}.
\]

Let $V\subset\mathbb P^N(\mathbb C)$ be an irreducible projective variety of dimension $n$,
and let $I(V)$ be its homogeneous ideal. Let $f:\mathbb C\to V$ be a holomorphic curve. We
say that $f$ is algebraically nondegenerate over $\mathcal K_{\mathcal Q}$ if
$P(\tilde f)\not\equiv0$ for every homogeneous polynomial
$P\in\mathcal K_{\mathcal Q}[x_0,\dots,x_N]$ with
$P\notin I(V)\cdot\mathcal K_{\mathcal Q}[x_0,\dots,x_N]$.

\begin{definition}[see \cite{QuangJGA}]\label{def:Delta}
Let $V\subset\mathbb{P}^N(\mathbb{C})$ be a projective variety of dimension $n$ and
$\mathcal{P}=\{P_1,\dots,P_s\}$ a family of moving hypersurfaces such that
$V\not\subset P_j(z)^*$ for generic $z$. The distributive constant of $\mathcal{P}$
with respect to $V$ is
\[
  \Delta_{\mathcal{P},V}:=\max_{\varnothing\ne\Gamma\subset\{1,\dots,s\}}
  \frac{\sharp\Gamma}{\dim V-\dim\big(V\cap\bigcap_{j\in\Gamma}P_j(z)^*\big)}
\]
for generic $z$, with the convention $\dim\varnothing=-\infty$; that is, only
subsets $\Gamma$ with $V\cap\bigcap_{j\in\Gamma}P_j(z)^*\neq\varnothing$ contribute.
In Theorem~\ref{thm:main}, $\Delta_{\mathcal{Q},V}$ is taken for the whole family
$\mathcal{Q}=\{Q,Q_0,\dots,Q_q\}$.
\end{definition}

\subsection*{Nevanlinna theory on angular domains}

Let $\alpha<\beta$ with $\beta-\alpha\le2\pi$. We set
$\Omega_{\alpha,\beta}=\{\rho e^{i\varphi}:\rho>0,\ \alpha<\varphi<\beta\}$ and
$\omega=\pi/(\beta-\alpha)$. Let $h$ be a meromorphic function on $\mathbb C$. Following
\cite{GO} and \cite{Zheng15}, we define
\[
\begin{aligned}
  A_{\alpha,\beta}(r,h)&=\frac\omega\pi\int_1^r\Big(\frac1{t^\omega}-\frac{t^\omega}{r^{2\omega}}\Big)
  \big[\log^+|h(te^{i\alpha})|+\log^+|h(te^{i\beta})|\big]\frac{dt}t,\\
  B_{\alpha,\beta}(r,h)&=\frac{2\omega}{\pi r^\omega}\int_\alpha^\beta
  \log^+|h(re^{i\varphi})|\sin\omega(\varphi-\alpha)\,d\varphi,\\
  C_{\alpha,\beta}(r,h)&=2\sum_{1\le\rho_n\le r,\ \alpha\le\varphi_n\le\beta}
  \Big(\frac1{\rho_n^\omega}-\frac{\rho_n^\omega}{r^{2\omega}}\Big)\sin\omega(\varphi_n-\alpha),
\end{aligned}
\]
where $\{\rho_ne^{i\varphi_n}\}$ are the poles of $h$, counted with multiplicities, with
$\varphi_n$ chosen in $[\alpha,\alpha+2\pi)$. The angular Nevanlinna characteristic of $h$ on
$\Omega_{\alpha,\beta}$ is
\[
  S_{\alpha,\beta,h}(r)=A_{\alpha,\beta}(r,h)+B_{\alpha,\beta}(r,h)+C_{\alpha,\beta}(r,h).
\]

The quantities $A_{\alpha,\beta}(r,h)$, $B_{\alpha,\beta}(r,h)$ and $C_{\alpha,\beta}(r,h)$
depend only on the values of $h$ on $\{z\in\overline{\Omega}_{\alpha,\beta}:1\le|z|\le r\}$.
In \cite{Zheng15}, these notions are considered for holomorphic curves on a closed angle.
All functions and curves in this paper are defined on $\mathbb C$, and we apply these
notions to their restrictions to angles.

\begin{lemma}[Carleman formula, see {\cite[Theorem~3.1]{GO}}]\label{lem:Carleman}
Let $h$ be a nonzero meromorphic function on $\mathbb C$. Then
\[
\begin{aligned}
  C_{\alpha,\beta}\Big(r,\frac1h\Big)-C_{\alpha,\beta}(r,h)
  =\ &\frac\omega\pi\int_1^r\Big(\frac1{t^\omega}-\frac{t^\omega}{r^{2\omega}}\Big)
  \big[\log|h(te^{i\alpha})|+\log|h(te^{i\beta})|\big]\frac{dt}t\\
  &+\frac{2\omega}{\pi r^\omega}\int_\alpha^\beta\log|h(re^{i\varphi})|\sin\omega(\varphi-\alpha)\,d\varphi+O(1).
\end{aligned}
\]
\end{lemma}

Let $f:\mathbb C\to\mathbb P^N(\mathbb C)$ be a holomorphic curve with a reduced
representation $\tilde f$. The angular characteristic of $f$ is defined by
\begin{align*}
 S_{\alpha,\beta,f}(r)& =\frac\omega\pi\int_1^r\Big(\frac1{t^\omega}-\frac{t^\omega}{r^{2\omega}}\Big)
  \big[\log\|\tilde f(te^{i\alpha})\|+\log\|\tilde f(te^{i\beta})\|\big]\frac{dt}t\\
  & +\frac{2\omega}{\pi r^\omega}\int_\alpha^\beta\log\|\tilde f(re^{i\varphi})\|\sin\omega(\varphi-\alpha)\,d\varphi .
\end{align*}
By Lemma~\ref{lem:Carleman}, $S_{\alpha,\beta,f}$ does not depend on the choice of the reduced
representation, up to a bounded term. For a moving hypersurface $Q$, we denote by
$S_{\alpha,\beta,Q}(r)$ the angular characteristic of the map
$(a_I)_{I\in\mathcal T_d}:\mathbb C\to\mathbb P^M(\mathbb C)$, i.e. $S_{\alpha,\beta,f}$
with $\|\tilde f\|$ replaced by $\|Q\|$.

Let $Q$ be a moving hypersurface of degree $d$ with $Q(\tilde f)\not\equiv0$, and let
$\delta$ be a positive integer or $\delta=+\infty$. Let $\{\rho_ne^{i\varphi_n}\}$ be the
zeros of $Q(\tilde f)$, with $\varphi_n$ chosen in $[\alpha,\alpha+2\pi)$. We define
\[
  C^{[\delta]}_{\alpha,\beta,f}(r,Q)=2\sum_{1\le\rho_n\le r,\ \alpha\le\varphi_n\le\beta}
  \min\{\delta,\operatorname{ord}_{Q(\tilde f)}(\rho_ne^{i\varphi_n})\}
  \Big(\frac1{\rho_n^\omega}-\frac{\rho_n^\omega}{r^{2\omega}}\Big)\sin\omega(\varphi_n-\alpha),
\]
where each zero is counted once, and
\[
  N^{[\delta]}_{\alpha,\beta,f}(r,Q)=\int_1^r\frac{n^{[\delta]}_{\alpha,\beta}(t)}t\,dt,\qquad
  n^{[\delta]}_{\alpha,\beta}(t)=\sum_{z\in\Omega_{\alpha,\beta},\,|z|\le t}
  \min\{\delta,\nu_{Q(\tilde{f}}(z)\}.
\]
We omit the superscript $[\delta]$ if $\delta=+\infty$. Note that
$C_{\alpha,\beta,f}(r,Q)=C_{\alpha,\beta}(r,1/Q(\tilde{f}))$, and that the zeros on the rays
$\arg z=\alpha,\beta$ do not contribute to $C^{[\delta]}_{\alpha,\beta,f}(r,Q)$. The angular
proximity functions of $f$ with respect to $Q$ are defined by
\[
\begin{aligned}
  A_{\alpha,\beta,f}(r,Q)&=\frac\omega\pi\int_1^r\Big(\frac1{t^\omega}-\frac{t^\omega}{r^{2\omega}}\Big)
  \log\frac{\|\tilde{f}(te^{i\alpha})\|^d\|\tilde{f}(te^{i\beta})\|^d}
  {|Q(\tilde{f})(te^{i\alpha})\,Q(\tilde f)(te^{i\beta})|}\frac{dt}t,\\
  B_{\alpha,\beta,f}(r,Q)&=\frac{2\omega}{\pi r^\omega}\int_\alpha^\beta
  \log\frac{\|\tilde{f}(re^{i\varphi})\|^d}{|Q(\tilde{f})(re^{i\varphi})|}\sin\omega(\varphi-\alpha)\,d\varphi .
\end{aligned}
\]
Applying Lemma~\ref{lem:Carleman} to $Q(\tilde{f})$, we obtain the first main theorem.

\begin{lemma}[see \cite{QBMS}]\label{lem:FMT}
Let $Q$ be a moving hypersurface of degree $d$ with $Q(\tilde{f})\not\equiv0$. Then
\[
  d\,S_{\alpha,\beta,f}(r)=A_{\alpha,\beta,f}(r,Q)+B_{\alpha,\beta,f}(r,Q)
  +C_{\alpha,\beta,f}(r,Q)+O(1).
\]
\end{lemma}

Assume that $\beta-\alpha<2\pi$, and fix $\varepsilon_0>0$ with
$\beta-\alpha+2\varepsilon_0<2\pi$. Let $\mathcal F$ be a finite set of holomorphic curves
from $\mathbb C$ into projective spaces or meromorphic functions on $\mathbb C$. We denote
by $R_{\alpha,\beta}(r,\mathcal F)$ any quantity such that
\[
  \Big\|\ R_{\alpha,\beta}(r,\mathcal F)\le K\Big(\max_{F\in\mathcal F}
  \log^+S_{\alpha-\varepsilon_0,\beta+\varepsilon_0,F}(r)+\log^+r+1\Big)
\]
for some constant $K>0$. We write $R_{\alpha,\beta}(r,f)$ if $\mathcal F=\{f\}$.

\begin{lemma}[see {\cite[Lemma~2.3]{Zheng15}}]\label{lem:logder}
Let $g$ be a nonzero meromorphic function on $\mathbb C$ and $k$ a positive integer. Then
\[
  \Big\|\ A_{\alpha,\beta}\Big(r,\frac{g^{(k)}}g\Big)+B_{\alpha,\beta}\Big(r,\frac{g^{(k)}}g\Big)
  =R_{\alpha,\beta}(r,g).
\]
\end{lemma}

\section{P\'olya peaks and the spread relation}\label{sec:spread}

\begin{definition}[see \cite{Edrei65}, also \cite{Baernstein73}]\label{def:Polya}
Let $T:[1,\infty)\to\mathbb R$ and $\sigma\in(0,\infty)$. A positive increasing unbounded
sequence $\{r_m\}$ is called a sequence of P\'olya peaks of order $\sigma$ of $T$ if
$T(r_m)>0$ for all $m$ and there exist sequences $\{r_m'\}$, $\{r_m''\}$ and
$\{\varepsilon_m\}$ such that
\begin{itemize}
\item[(1)] $r_m'\to\infty$, $r_m/r_m'\to\infty$, $r_m''/r_m\to\infty$ and $\varepsilon_m\to0$
  as $m\to\infty$;
\item[(2)] $T(t)\le(1+\varepsilon_m)\big(t/r_m\big)^{\sigma}T(r_m)$ for
  $r_m'\le t\le r_m''$.
\end{itemize}
The sequence $\{r_m\}$ is called strong if, in addition, there are a sequence
$\varepsilon_m'\to0$ and a constant $K_0>0$ such that
\begin{equation}\label{eq:strong}
  \frac{T(t)}{t^{\sigma-\varepsilon_m'}}\le K_0\frac{T(r_m)}{r_m^{\sigma-\varepsilon_m'}}
  \qquad(1\le t\le r_m).
\end{equation}
\end{definition}

If $f:\mathbb C\to\mathbb P^N(\mathbb C)$ is a nonconstant holomorphic curve, then
$T_f(r)>0$ for $r>0$. We use Definition~\ref{def:Polya} mainly for $T=T_f$.
A subsequence of a sequence of P\'olya peaks of order $\sigma$ is again such a sequence.

It follows directly from Definition~\ref{def:Polya} that a subsequence of a sequence of
(strong) P\'olya peaks of order $\sigma$ is again such a sequence.

\begin{lemma}[see {\cite[Theorem~1.1.3]{Zheng10}} and {\cite[Section~4]{Zheng15}}]\label{lem:existpeaks}
Let $f:\mathbb C\to\mathbb P^N(\mathbb C)$ be a holomorphic curve of lower order
$\tau<\infty$ and order $\lambda\in(0,\infty]$, and let $\sigma\in(0,\infty)$ with
$\tau\le\sigma\le\lambda$. Then for every set $E\subset[1,\infty)$ of finite logarithmic
measure, there is a sequence of strong P\'olya peaks of order $\sigma$ of $T_f$ outside $E$.
\end{lemma}

In Theorem~\ref{thm:spread}, the hypersurface $Q$ is slow only outside a set of finite
measure. To deal with this, we need the following lemma. By this lemma, P\'olya peaks remain
P\'olya peaks after adding a term which is small outside a set of finite measure. If
$T_Q(r)=o(T_f(r))$ holds for all large $r$, the lemma is not needed.

\begin{lemma}\label{lem:peaks}
Let $T_1:[1,\infty)\to(0,\infty)$ be nondecreasing with $T_1(r)\to\infty$, and let
$\{r_m\}$ be a sequence of P\'olya peaks of order $\sigma\in(0,\infty)$ of $T_1$.
Let $T:[1,\infty)\to\mathbb R$, and let $T_2:[1,\infty)\to[0,\infty)$ be nondecreasing.
Assume that there exist a constant $C\ge0$, a set $E\subset[1,\infty)$ of finite Lebesgue
measure and a function $\eta(r)\to0$ $(r\to\infty)$ such that
\[
  |T(r)-T_1(r)|\le T_2(r)+C\quad(r\ge1),\qquad T_2(r)\le\eta(r)\,T_1(r)\quad(r\notin E).
\]
Then, after discarding finitely many terms, $\{r_m\}$ is a sequence of P\'olya peaks of
order $\sigma$ of $T$.
\end{lemma}

\begin{proof}
Let $\{r_m'\},\{r_m''\},\{\varepsilon_m\}$ be the sequences in the definition of P\'olya
peaks of $T_1$. Put $\ell=\operatorname{meas}E$ and $\eta^*(t)=\sup_{s\ge t}|\eta(s)|$,
so that $\eta^*(t)\to0$. Discarding finitely many $m$, we may assume that $r_m'>\ell$ and
$r_m'\le r_m\le r_m''/2$. Fix $m$ and $t\in[r_m',r_m''/2]$. Since $t>\ell$, the interval
$[t,2t]$ contains a point $t^*\notin E$. As $T_1,T_2$ are nondecreasing and $2t\le r_m''$,
\[
  T_2(t)\le T_2(t^*)\le\eta^*(t)\,T_1(t^*)\le\eta^*(r_m')\,T_1(2t)
  \le(1+\varepsilon_m)2^{\sigma}\eta^*(r_m')\Big(\frac{t}{r_m}\Big)^{\sigma}T_1(r_m).
\]
Moreover, $(t/r_m)^{\sigma}T_1(r_m)\ge T_1(t)/(1+\varepsilon_m)\ge T_1(r_m')/(1+\varepsilon_m)$,
hence $C\le\kappa_m(t/r_m)^{\sigma}T_1(r_m)$ with
$\kappa_m:=C(1+\varepsilon_m)/T_1(r_m')\to0$. Setting
$\theta_m:=(1+\varepsilon_m)2^{\sigma}\eta^*(r_m')+\kappa_m\to0$, we obtain, for
$r_m'\le t\le r_m''/2$,
\[
  T_2(t)+C\le\theta_m\Big(\frac{t}{r_m}\Big)^{\sigma}T_1(r_m),\qquad
  T(t)\le T_1(t)+T_2(t)+C\le(1+\varepsilon_m+\theta_m)\Big(\frac{t}{r_m}\Big)^{\sigma}T_1(r_m).
\]
Taking $t=r_m$ in the first of these two inequalities, we get
$T(r_m)\ge T_1(r_m)-T_2(r_m)-C\ge(1-\theta_m)T_1(r_m)$. Therefore
\[
  \frac{T(t)}{T(r_m)}\le\frac{1+\varepsilon_m+\theta_m}{1-\theta_m}\Big(\frac{t}{r_m}\Big)^{\sigma}
  \qquad(r_m'\le t\le r_m''/2),
\]
so, after discarding finitely many $m$, $\{r_m\}$ is a sequence of P\'olya peaks of order
$\sigma$ of $T$, with the sequences $\{r_m'\}$, $\{r_m''/2\}$ and
$\{(1+\varepsilon_m+\theta_m)/(1-\theta_m)-1\}$.
\end{proof}

We now prove Theorem~\ref{thm:spread}. We follow the proof of the spread relation in
\cite{Baernstein73} and \cite{Niino85}. Here the P\'olya peaks may have
arbitrary order, and $Q$ is a slowly moving hypersurface, whose slowness is used only through
Lemma~\ref{lem:peaks}.

\medskip\noindent
{\itshape Proof of Theorem~\ref{thm:spread}.}

We identify $\mathbb R/2\pi\mathbb Z$ with $(-\pi,\pi]$. Since $\lambda(f)>0$, $f$ is not rational. Hence some quotient
$f_j/f_i$ is a transcendental meromorphic function $g$ with $T(r,g)\le T_f(r)+O(1)$.
Therefore $\log r=o(T_f(r))$.

Let $\tilde a=(a_I)_{I\in\mathcal T_d}$ be the reduced representation of $Q$.
Multiplying $\tilde{f}$ and $\tilde a$ by nonzero constants, we may assume that
$\|v_d(\tilde{f}(0))\|=\|\tilde a(0)\|=1$. Put $\Phi=Q(\tilde{f})$. Let $k\ge0$ be the
order of $\Phi$ at $0$. We choose a constant $c\ne0$ such that $h(z):=cz^{-k}\Phi(z)$
satisfies $h(0)=1$. Put
\[
  u=\log\|v_d(\tilde{f})\|+\log\|\tilde a\|,\qquad G=u-\log|h|,
\]
\[
  T(r)=\frac1{2\pi}\int_{-\pi}^{\pi}u(re^{i\theta})\,d\theta,\qquad N(r)=N(r,0,h).
\]
The functions $u$ and $\log|h|$ are subharmonic on $\mathbb C$, and $u(0)=\log|h(0)|=0$.
We have $T(r)=T_F(r)+T_Q(r)$, where
$T_F(r)=\frac1{2\pi}\int_{-\pi}^{\pi}\log\|v_d(\tilde{f}(re^{i\theta}))\|\,d\theta$.
By \eqref{eq:veronese},
\begin{equation}\label{eq:spr0}
  |T_F(r)-d\,T_f(r)|\le\log c_{N,d}.
\end{equation}
We also have $N_f(r,Q)=N(r)+k\log r$. By Jensen's formula,
$\frac1{2\pi}\int_{-\pi}^{\pi}\log|h(re^{i\theta})|\,d\theta=N(r)$. Hence
\begin{equation}\label{eq:spr1}
  \frac1{2\pi}\int_{-\pi}^{\pi}G(re^{i\theta})\,d\theta=T(r)-N(r).
\end{equation}
Since $|h|=|c|\,|z|^{-k}|\Phi|$, we have $G=\psi_{Q,f}-\log|c|+k\log|z|$. As
$\psi_{Q,f}\ge0$, we get
\begin{equation}\label{eq:spr2}
  G(z)\ge-\log|c|+k\log|z|,
\end{equation}
and
\[
  E_\Lambda(r)=\{\theta\in(-\pi,\pi]:G(re^{i\theta})>\Lambda_1(r)\},\qquad
  \Lambda_1(r):=\Lambda(r)+k\log r-\log|c|.
\]
Since $T_Q\ge0$, \eqref{eq:spr0} gives $T\ge d\,T_f-\log c_{N,d}$. Hence $\Lambda_1(r)=o(T(r))$.

The function $T_Q$ is nondecreasing and
nonnegative. By \eqref{eq:spr0}, $|T-d\,T_f|\le T_Q+\log c_{N,d}$. Since $Q$ is slow,
$T_Q(r)\le\eta(r)\,d\,T_f(r)$ for $r$ outside a set of finite measure, where
$\eta(r)\to0$. By Lemma~\ref{lem:peaks}, after discarding finitely many terms, $\{r_m\}$ is a sequence of
P\'olya peaks of order $\sigma$ of $T$.
Let $\{r_m'\},\{r_m''\},\{\varepsilon_m\}$ be the corresponding sequences, i.e.
$r_m'\to\infty$, $r_m/r_m'\to\infty$, $r_m''/r_m\to\infty$, $\varepsilon_m\to0$ and
\begin{equation}\label{eq:sprpeak}
  T(t)\le(1+\varepsilon_m)\Big(\frac t{r_m}\Big)^{\sigma}T(r_m)\qquad(r_m'\le t\le r_m'').
\end{equation}
Moreover, $N(r)\le N_f(r,Q)$ and $T\ge d\,T_f-\log c_{N,d}$. Hence
\[
  \limsup_{r\to\infty}\frac{N(r)}{T(r)}\le
  \limsup_{r\to\infty}\frac{N_f(r,Q)}{d\,T_f(r)-\log c_{N,d}}=1-\delta .
\]
Therefore, for every $\varepsilon>0$ there is $t_\varepsilon\ge1$ such that
\begin{equation}\label{eq:spr3}
  N(t)\le(1-\delta+\varepsilon)\,T(t)\qquad(t\ge t_\varepsilon).
\end{equation}

For $z=re^{i\theta}$ with $r>0$ and
$0\le\theta\le\pi$, put
\[
  T^*(re^{i\theta})=\sup_E\frac1{2\pi}\int_EG(re^{i\varphi})\,d\varphi+N(r),
\]
where the supremum is taken over all measurable sets $E\subset(-\pi,\pi]$ with
$\operatorname{meas}E=2\theta$, and put $T^*(0)=0$. By \eqref{eq:spr1},
\[
  T^*(-r)=T(r),\qquad T^*(r)=N(r).
\]
Since $G=u-\log|h|$, where $u$ and $\log|h|$ are subharmonic on $\mathbb C$,
$u(0)=\log|h(0)|=0$ and $N(r)=\frac1{2\pi}\int_{-\pi}^{\pi}\log|h(re^{i\theta})|\,d\theta$,
the function $T^*$ is subharmonic in $\{\operatorname{Im}z>0\}$ and continuous on
$\{\operatorname{Im}z\ge0\}$.

Let $r\ge1$ and let $E\subset(-\pi,\pi]$ with $\operatorname{meas}E=2\theta$. By
\eqref{eq:spr1} and \eqref{eq:spr2},
\[
  \frac1{2\pi}\int_EG(re^{i\varphi})\,d\varphi
  =T(r)-N(r)-\frac1{2\pi}\int_{(-\pi,\pi]\setminus E}G(re^{i\varphi})\,d\varphi
  \le T(r)-N(r)+\frac{\pi-\theta}{\pi}\big(\log|c|-k\log r\big).
\]
Hence $T^*(re^{i\theta})\le T(r)+\log^+|c|$ for $r\ge1$. Since $T^*$ is continuous on
$\{\operatorname{Im}z\ge0\}$ and $T(r)\ge u(0)=0$, there is a constant $K>0$ such that
\begin{equation}\label{eq:spr4}
  T^*(re^{i\theta})\le T(r)+K\qquad(r\ge0,\ 0\le\theta\le\pi).
\end{equation}

Put
\[
  \gamma=\frac1{2\pi}\min\Big\{2\pi,\frac4\sigma\arcsin\sqrt{\frac\delta2}\Big\},
  \qquad a=\gamma\sigma .
\]
Then $0<\gamma\le1$ and $0<a\le\frac12$. Moreover,
\begin{equation}\label{eq:spr5}
  1-\delta\le\cos\pi a .
\end{equation}
Indeed, if $\gamma<1$, then $\pi a=2\arcsin\sqrt{\delta/2}$ and $\cos\pi a=1-\delta$.
If $\gamma=1$, then $\pi a\le2\arcsin\sqrt{\delta/2}\le\pi/2$, and \eqref{eq:spr5} follows.

Let $v(z)=T^*(z^\gamma)$ for $\operatorname{Im}z\ge0$, where $z^\gamma$ is the principal
branch. Since $z\mapsto z^\gamma$ maps $\{\operatorname{Im}z>0\}$ conformally into itself,
$v$ is subharmonic in $\{\operatorname{Im}z>0\}$ and continuous on
$\{\operatorname{Im}z\ge0\}$. By the definition of $T^*$ and \eqref{eq:spr4},
\begin{equation}\label{eq:spr6}
  v(t)=N(t^\gamma),\quad v(-t)\le T(t^\gamma)+K,\quad v(Re^{i\varphi})\le T(R^\gamma)+K
  \quad(t>0,\ R>0,\ 0\le\varphi\le\pi).
\end{equation}

Let $P(x,z)=\dfrac{\operatorname{Im}z}{\pi|x-z|^2}$ $(x\in\mathbb R)$ be the Poisson kernel of
$\{\operatorname{Im}z>0\}$. For $R>0$ and $z$ in the half-disk
$\{|z|<R,\ \operatorname{Im}z>0\}$, the Poisson integral formula for the half-disk gives
\[
  v(z)\le\int_{-R}^{R}v(x)A_R(x,z)\,dx+\int_0^{\pi}v(Re^{i\varphi})B_R(\varphi,z)\,d\varphi,
\]
where
\[
  A_R(x,z)=P(x,z)-\frac{R^2\operatorname{Im}z}{\pi|R^2-xz|^2},\qquad
  B_R(\varphi,z)=\frac{2R\operatorname{Im}z\,(R^2-|z|^2)\sin\varphi}
  {\pi|Re^{i\varphi}-z|^2|Re^{i\varphi}-\bar z|^2}.
\]
We have $0\le A_R(x,z)\le P(x,z)$. If $|z|\le R/2$, then
$|Re^{i\varphi}-z|,|Re^{i\varphi}-\bar z|\ge R/2$, hence $0\le B_R(\varphi,z)\le32|z|/(\pi R)$.
The functions $N(t^\gamma)$ and $T(t^\gamma)+K$ are nonnegative. Therefore
\eqref{eq:spr6} gives, for $z=re^{i\theta}$ with $0<r\le R/2$ and $0<\theta<\pi$,
\begin{equation}\label{eq:spr7}
  v(z)\le\int_0^RN(t^\gamma)P(t,z)\,dt+\int_0^R\big(T(t^\gamma)+K\big)P(-t,z)\,dt
  +\frac{32r}{R}\big(T(R^\gamma)+K\big).
\end{equation}

We also need the following identities. Let $0<a<1$ and $z=re^{i\theta}$ with
$0<\theta<\pi$. Then
\begin{equation}\label{eq:spr8}
  \int_0^\infty t^aP(t,z)\,dt=\frac{r^a\sin a(\pi-\theta)}{\sin a\pi},\qquad
  \int_0^\infty t^aP(-t,z)\,dt=\frac{r^a\sin a\theta}{\sin a\pi},
\end{equation}
and $\int_0^\infty P(t,z)\,dt+\int_0^\infty P(-t,z)\,dt=1$. Indeed, each right-hand side in
\eqref{eq:spr8} is a nonnegative harmonic function in $\{\operatorname{Im}z>0\}$, continuous
on $\{\operatorname{Im}z\ge0\}$ and $O(|z|^a)$ with $a<1$. Hence it is the Poisson integral
of its boundary values. These boundary values are $t^a$ on one half-axis and $0$ on the
other.

Put
\[
  s_m=r_m^{1/\gamma},\qquad t_m'=(r_m')^{1/\gamma},\qquad R_m=(r_m'')^{1/\gamma}.
\]
Fix $\varepsilon\in(0,\delta)$. For all large $m$ we have $r_m'\ge t_\varepsilon$ and $2s_m\le R_m$.
Let $z=s_me^{i\theta}$ with $0<\theta<\pi$. We apply \eqref{eq:spr7} with $R=R_m$.

For $t_m'\le t\le R_m$ we have $r_m'\le t^\gamma\le r_m''$. By \eqref{eq:sprpeak} and
\eqref{eq:spr3},
\[
  T(t^\gamma)\le(1+\varepsilon_m)\Big(\frac t{s_m}\Big)^{a}T(r_m),\qquad
  N(t^\gamma)\le(1-\delta+\varepsilon)(1+\varepsilon_m)\Big(\frac t{s_m}\Big)^{a}T(r_m).
\]
For $0<t\le t_m'$, the functions $N$ and $T$ are nondecreasing, and
$N(r_m')\le T(r_m')$ by \eqref{eq:spr3}, since $\varepsilon<\delta$. Hence
$N(t^\gamma)\le N(r_m')\le T(r_m')$ and $T(t^\gamma)\le T(r_m')$.
Moreover, by \eqref{eq:sprpeak},
\[
  T(r_m')\le(1+\varepsilon_m)\Big(\frac{r_m'}{r_m}\Big)^{\sigma}T(r_m),\qquad
  T(R_m^\gamma)=T(r_m'')\le(1+\varepsilon_m)\Big(\frac{r_m''}{r_m}\Big)^{\sigma}T(r_m).
\]
Note that $s_m/R_m=(r_m/r_m'')^{1/\gamma}$. Combining these estimates with \eqref{eq:spr7}
and \eqref{eq:spr8}, we obtain
\[
\begin{aligned}
  v(s_me^{i\theta})\le\ &(1+\varepsilon_m)T(r_m)\,
  \frac{(1-\delta+\varepsilon)\sin a(\pi-\theta)+\sin a\theta}{\sin a\pi}
  +T(r_m')+K\\
  &+32(1+\varepsilon_m)\Big(\frac{r_m}{r_m''}\Big)^{(1-a)/\gamma}T(r_m)
  +32K\Big(\frac{r_m}{r_m''}\Big)^{1/\gamma}.
\end{aligned}
\]
We have $\sin a\theta=\sin a\pi\cos a(\pi-\theta)-\cos a\pi\sin a(\pi-\theta)$. By
\eqref{eq:spr5} and $0\le\sin a(\pi-\theta)\le1$,
\[
  (1-\delta+\varepsilon)\sin a(\pi-\theta)+\sin a\theta\le\sin a\pi\cos a(\pi-\theta)+\varepsilon .
\]
Since $r_m'/r_m\to0$, $r_m/r_m''\to0$, $a<1$ and $T(r_m)\to\infty$, it follows that
\[
  \limsup_{m\to\infty}\ \sup_{0<\theta<\pi}
  \Big(\frac{v(s_me^{i\theta})}{T(r_m)}-\cos a(\pi-\theta)\Big)\le\frac{\varepsilon}{\sin a\pi}.
\]
Since $\varepsilon\in(0,\delta)$ is arbitrary and $v$ is continuous, there is a sequence
$\alpha_m\to0$ such that
\begin{equation}\label{eq:spr9}
  v(s_me^{i\theta})\le T(r_m)\big(\cos a(\pi-\theta)+\alpha_m\big)\qquad(0\le\theta<\pi).
\end{equation}
Put $\ell_m=\operatorname{meas}E_\Lambda(r_m)\le2\pi$. On
$(-\pi,\pi]\setminus E_\Lambda(r_m)$ we have $G(r_me^{i\varphi})\le \Lambda_1(r_m)$. Hence, by
\eqref{eq:spr1} and the definition of $T^*$,
\[
  T(r_m)-N(r_m)\le\frac1{2\pi}\int_{E_\Lambda(r_m)}G(r_me^{i\varphi})\,d\varphi+L_1^+(r_m)
  \le T^*(r_me^{i\ell_m/2})-N(r_m)+\Lambda_1^+(r_m).
\]
Since $\Lambda_1(r)=o(T(r))$, this and \eqref{eq:spr4} give
\begin{equation}\label{eq:spr10}
  \lim_{m\to\infty}\frac{T^*(r_me^{i\ell_m/2})}{T(r_m)}=1 .
\end{equation}
Let $\mathcal M=\{m:\ell_m<2\pi\gamma\}$. If $\mathcal M$ is finite, then
$\liminf\ell_m\ge2\pi\gamma$. Assume that $\mathcal M$ is infinite. For $m\in\mathcal M$,
put $\theta_m=\ell_m/(2\gamma)\in[0,\pi)$. Then $r_me^{i\ell_m/2}=(s_me^{i\theta_m})^\gamma$,
so $T^*(r_me^{i\ell_m/2})=v(s_me^{i\theta_m})$. By \eqref{eq:spr9} and \eqref{eq:spr10},
\[
  \liminf_{m\to\infty,\ m\in\mathcal M}\cos a(\pi-\theta_m)\ge1 .
\]
Since $0\le a(\pi-\theta_m)\le a\pi\le\pi/2$, we get $\theta_m\to\pi$, i.e.
$\ell_m\to2\pi\gamma$ as $m\to\infty$, $m\in\mathcal M$. Therefore
\[
  \liminf_{m\to\infty}\operatorname{meas}E_\Lambda(r_m)\ge2\pi\gamma
  =\min\Big\{2\pi,\frac4\sigma\arcsin\sqrt{\frac\delta2}\Big\}.
\]
This proves Theorem~\ref{thm:spread}.
\hspace*{\fill}~\QED\par\medskip

For an angle $\Omega_{\alpha,\beta}$ with $\omega=\pi/(\beta-\alpha)$ and for a ray system
$D=D(\alpha_1,\beta_1,\dots,\alpha_p,\beta_p)$, set
\[
  B^\circ_{\alpha,\beta,f}(r,Q)=\frac{2\omega}{\pi r^{\omega}}\int_\alpha^\beta
  \psi_{Q,f}(re^{i\varphi})\sin\omega(\varphi-\alpha)\,d\varphi,\qquad
  W^\circ(r,D,Q,f)=\max_{1\le j\le p} r^{\omega_j}B^\circ_{\alpha_j,\beta_j,f}(r,Q).
\]
As a consequence of Theorem~\ref{thm:spread}, we obtain a lower bound for $W^\circ$ at
P\'olya peaks in terms of $T_f$. The following theorem extends \cite[Theorem~4.1]{Zheng15}
to slowly moving hypersurfaces.

\begin{theorem}\label{thm:TW}
Let $f:\mathbb C\to\mathbb P^N(\mathbb C)$ be a holomorphic curve of lower order
$\tau<\infty$ and order $\lambda\in(0,\infty]$. Let $Q$ be a moving hypersurface of degree
$d$ in $\mathbb P^N(\mathbb C)$, slow with respect to $f$, such that
$Q(\tilde{f})\not\equiv0$ and $\delta:=\delta_f(Q)>0$. Let
$D=D(\alpha_1,\beta_1,\dots,\alpha_p,\beta_p)$ be a ray system, and let $\sigma$ be a real
number with $0<\sigma<\infty$ and $\tau\le\sigma\le\lambda$, such that
\begin{equation}\label{eq:gapTW}
  \sum_{j=1}^{p}(\alpha_{j+1}-\beta_j)<\frac4\sigma\arcsin\sqrt{\frac\delta2}.
\end{equation}
Then for every sequence $\{r_m\}$ of P\'olya peaks of order $\sigma$ of $T_f$, there
exist a constant $K>0$ and an integer $m_0$ such that
\[
  d\,T_f(r_m)\le K\,W^\circ(r_m,D,Q,f)\qquad(m\ge m_0).
\]
\end{theorem}

Theorem~\ref{thm:TW} requires neither a nondegeneracy assumption on $f$ nor any
information on the variety containing $f(\mathbb C)$; only $Q(\tilde{f})\not\equiv0$ is
needed.

\medskip\noindent
{\itshape Proof of Theorem~\ref{thm:TW}.}
We follow the argument of \cite[Theorem~4.1]{Zheng15}, with
\cite[Lemma~4.1]{Zheng15} replaced by Theorem~\ref{thm:spread}. Put
$s=\min\{2\pi,\frac4\sigma\arcsin\sqrt{\delta/2}\}$ and
$g=\sum_{j=1}^p(\alpha_{j+1}-\beta_j)$, so that $g<s$ by \eqref{eq:gapTW}. Fix $\varepsilon$
with $0<\varepsilon<\frac12\min_j(\beta_j-\alpha_j)$ and $g+(2p+1)\varepsilon<s$, and set
$I_j=(\alpha_j+\varepsilon,\beta_j-\varepsilon)$. Since
$\sum_{j=1}^p(\beta_j-\alpha_j)+g=\alpha_{p+1}-\alpha_1=2\pi$, the complement of
$\bigcup_jI_j$ in $\mathbb R/2\pi\mathbb Z$ has measure $g+2p\varepsilon$. On $I_j$ we have
$\sin\omega_j(\varphi-\alpha_j)\ge\sin(\omega_j\varepsilon)>0$. Since $\psi_{Q,f}\ge0$, it
follows that for every measurable set $E\subset\mathbb R/2\pi\mathbb Z$,
\begin{equation}\label{eq:arcsector}
  r^{\omega_j}B^\circ_{\alpha_j,\beta_j,f}(r,Q)\ge\frac{2\omega_j}{\pi}\sin(\omega_j\varepsilon)
  \int_{I_j\cap E}\psi_{Q,f}(re^{i\varphi})\,d\varphi .
\end{equation}

Suppose that the theorem fails. Then for every $k\in\mathbb N$ there are infinitely many
$m$ with $k\,W^\circ(r_m,D,Q,f)<d\,T_f(r_m)$. Hence
\[
  \liminf_{m\to\infty}\frac{W^\circ(r_m,D,Q,f)}{d\,T_f(r_m)}=0 .
\]
Note that $W^\circ\ge0$, since $\psi_{Q,f}\ge0$, and that $T_f(r_m)>0$. Passing to a
subsequence, which is again a sequence of P\'olya peaks of order $\sigma$, we may assume
that
\[
  \rho_m:=\Big(\frac{W^\circ(r_m,D,Q,f)}{d\,T_f(r_m)}\Big)^{1/2}\longrightarrow0 .
\]
Put $\eta_m=\max\{\rho_m,1/m\}$. Then $\eta_m>0$, $\eta_m\to0$ and
$W^\circ(r_m,D,Q,f)\le\eta_m^2\,d\,T_f(r_m)$. Define $\Lambda(r)=\eta_m\,d\,T_f(r)$ for
$r_{m-1}<r\le r_m$ (with $r_0=0$). Since $T_f(r)>0$ for $r>0$, $\Lambda$ is positive, and
$\Lambda(r)=o(T_f(r))$ as $r\to\infty$.

By Theorem~\ref{thm:spread}, $\liminf_{m\to\infty}\operatorname{meas}E_\Lambda(r_m)\ge s$.
Hence $\operatorname{meas}E_\Lambda(r_m)>s-\varepsilon/2$ for all large $m$. The complement
of $\bigcup_jI_j$ in $\mathbb R/2\pi\mathbb Z$ has measure $g+2p\varepsilon$. Therefore, by
the choice of $\varepsilon$,
\[
  \operatorname{meas}\Big(E_\Lambda(r_m)\cap\bigcup_{j=1}^pI_j\Big)
  >s-\frac\varepsilon2-g-2p\varepsilon>\frac\varepsilon2 .
\]

Thus for each large $m$ there is $j(m)$ with
$\operatorname{meas}(E_\Lambda(r_m)\cap I_{j(m)})>\varepsilon/(2p)$. Passing to a further
subsequence, we may assume $j(m)=j_0$ for all $m$. Since $\psi_{Q,f}>\Lambda(r_m)$ on
$E_\Lambda(r_m)$, \eqref{eq:arcsector} gives
\[
  W^\circ(r_m,D,Q,f)\ge r_m^{\omega_{j_0}}B^\circ_{\alpha_{j_0},\beta_{j_0},f}(r_m,Q)
  \ge c_0\,\eta_m\,d\,T_f(r_m),\qquad
  c_0:=\frac{\omega_{j_0}\varepsilon\sin(\omega_{j_0}\varepsilon)}{\pi p}>0 .
\]
On the other hand,
$W^\circ(r_m,D,Q,f)=\rho_m^2\,d\,T_f(r_m)\le\eta_m^2\,d\,T_f(r_m)$. Hence
$c_0\le\eta_m\to0$, a contradiction.
\hspace*{\fill}~\QED\par\medskip

\section{The second main theorem on angular domains}\label{sec:smt}

We use the second main theorem of \cite{QBMS} in the following form, in which the
contribution of the coefficients of the hypersurfaces appears explicitly.

\begin{theorem}[see {\cite[Theorem~1.1]{QBMS}}]\label{thm:SMT}
Let $V\subset\mathbb P^N(\mathbb C)$ be an irreducible projective variety of dimension
$n$, and let $f:\mathbb C\to V$ be a holomorphic curve. Let
$\mathcal P=\{P_1,\dots,P_s\}$ be a family of moving hypersurfaces such that
$V\not\subset P_j(z)^*$ for generic $z$ $(1\le j\le s)$ and $f$ is algebraically
nondegenerate over $\mathcal K_{\mathcal P}$. Let $\beta-\alpha<2\pi$. Then for
every $\varepsilon>0$ there are a positive integer $M_0$ and a constant $K>0$ such that
\begin{align*}
  \Big\|\ (s-\Delta_{\mathcal P,V}(n+1)-\varepsilon)S_{\alpha,\beta,f}(r)
  &\le\sum_{j=1}^s\frac1{\deg P_j}C^{[M_0]}_{\alpha,\beta,f}(r,P_j)
  +R_{\alpha,\beta}(r,f)+R_{\alpha,\beta}(r,\mathcal P)\\
  &+K\sum_{j=1}^sS_{\alpha,\beta,P_j}(r).
\end{align*}
Here $M_0$ is given explicitly in \cite[Theorem~1.1]{QBMS}, and $K$ depends only on
$\mathcal P$, $V$ and $\varepsilon$.
\end{theorem}

\begin{remark}\label{rem:SMT}
The proof of Theorem~\ref{thm:SMT} is the proof of \cite[Theorem~1.1]{QBMS}. Its error terms
come from two sources. The lemma on logarithmic derivative (Lemma~\ref{lem:logder}) gives
$R_{\alpha,\beta}(r,f)+R_{\alpha,\beta}(r,\mathcal P)$. The other terms involve only
functions in $\mathcal K_{\mathcal P}$ and $\mathcal C_{\mathcal P}$. By the Carleman formula
(Lemma~\ref{lem:Carleman}), their contribution is bounded by
$K\sum_jS_{\alpha,\beta,P_j}(r)$; compare \cite[Section~3]{QuangJGA}, where the corresponding
estimate on $\mathbb C$ is given in terms of the characteristic functions of the
coefficients. In Theorem~\ref{thm:main} the hypersurfaces are slow on $\mathbb C$, and the
terms $S_{\alpha,\beta,P_j}$ are estimated at P\'olya peaks in Section~5.
\end{remark}

The following lemma is the analogue of \cite[Lemma~5.2]{QGrowth} for moving
hypersurfaces.

\begin{lemma}\label{lem:Bbound}
Let $V\subset\mathbb P^N(\mathbb C)$ be an irreducible projective variety of dimension $n$,
and let $f:\mathbb C\to V$ be a holomorphic curve. Let $\mathcal Q=\{Q,Q_0,\dots,Q_q\}$ be a family of moving hypersurfaces such that
$V\not\subset P(z)^*$ for generic $z$ $(P\in\mathcal Q)$, $f$ is algebraically
nondegenerate over $\mathcal K_{\mathcal Q}$ and $q+1\ge\Delta_{\mathcal Q,V}(n+1)$. Put $d=\deg Q$, and let $\beta-\alpha<2\pi$. Then for
every $\varepsilon\in(0,1)$ there are constants $M,K>0$ such that
\[
  \Big\|\ B^\circ_{\alpha,\beta,f}(r,Q)\le\varepsilon\,d\,S_{\alpha,\beta,f}(r)
  +M\sum_{j=0}^qC^{[1]}_{\alpha,\beta,f}(r,Q_j)
  +R_{\alpha,\beta}(r,f)+R_{\alpha,\beta}(r,\mathcal Q)
  +K\sum_{P\in\mathcal Q}S_{\alpha,\beta,P}(r).
\]
\end{lemma}

\begin{proof}
Put $d_j=\deg Q_j$ $(0\le j\le q)$. Let $f_i\not\equiv0$ be a component of $\tilde f$.
Since $\|\tilde f\|\ge|f_i|$, Lemma~\ref{lem:Carleman} applied to $f_i$ gives
$S_{\alpha,\beta,f}(r)\ge-O(1)$. We apply Theorem~\ref{thm:SMT} to $\mathcal P=\mathcal Q$.
Then $s=q+2$ and $s-\Delta_{\mathcal Q,V}(n+1)-\varepsilon\ge1-\varepsilon$. Moreover,
$C^{[M_0]}_{\alpha,\beta,f}(r,Q)\le C_{\alpha,\beta,f}(r,Q)$ and, since $d_j\ge1$,
\[
  \frac1{d_j}\,C^{[M_0]}_{\alpha,\beta,f}(r,Q_j)\le M_0\,C^{[1]}_{\alpha,\beta,f}(r,Q_j)
  \qquad(0\le j\le q).
\]
Multiplying by $d$, we get
\begin{equation}\label{eq:Bb1}
  \Big\|\ (1-\varepsilon)\,d\,S_{\alpha,\beta,f}(r)\le C_{\alpha,\beta,f}(r,Q)
  +dM_0\sum_{j=0}^qC^{[1]}_{\alpha,\beta,f}(r,Q_j)+d\,E(r),
\end{equation}
where $E(r)=R_{\alpha,\beta}(r,f)+R_{\alpha,\beta}(r,\mathcal Q)
+K\sum_{P\in\mathcal Q}S_{\alpha,\beta,P}(r)+O(1)$.

Put $\psi'=\log\frac{\|\tilde f\|^d\|Q\|}{|Q(\tilde f)|}$. By \eqref{eq:veronese} and
\eqref{eq:CS}, $\psi'\ge\psi_{Q,f}\ge0$. Put
\[
\begin{aligned}
  A'(r)&=\frac\omega\pi\int_1^r\Big(\frac1{t^\omega}-\frac{t^\omega}{r^{2\omega}}\Big)
  \big[\psi'(te^{i\alpha})+\psi'(te^{i\beta})\big]\frac{dt}t,\\
  B'(r)&=\frac{2\omega}{\pi r^\omega}\int_\alpha^\beta
  \psi'(re^{i\varphi})\sin\omega(\varphi-\alpha)\,d\varphi .
\end{aligned}
\]
Since $\psi'=\log\frac{\|\tilde f\|^d}{|Q(\tilde f)|}+\log\|Q\|$, we have
$A'(r)+B'(r)=A_{\alpha,\beta,f}(r,Q)+B_{\alpha,\beta,f}(r,Q)+S_{\alpha,\beta,Q}(r)$. Hence,
by Lemma~\ref{lem:FMT},
\[
  d\,S_{\alpha,\beta,f}(r)+S_{\alpha,\beta,Q}(r)=A'(r)+B'(r)+C_{\alpha,\beta,f}(r,Q)+O(1).
\]
Since
$\psi'\ge\psi_{Q,f}\ge0$, we get $A'(r)\ge0$ and $B'(r)\ge B^\circ_{\alpha,\beta,f}(r,Q)$. Hence
\[
  B^\circ_{\alpha,\beta,f}(r,Q)\le d\,S_{\alpha,\beta,f}(r)+S_{\alpha,\beta,Q}(r)
  -C_{\alpha,\beta,f}(r,Q)+O(1).
\]
Adding this inequality and \eqref{eq:Bb1}, we get
\[
  B^\circ_{\alpha,\beta,f}(r,Q)\le\varepsilon\,d\,S_{\alpha,\beta,f}(r)
  +dM_0\sum_{j=0}^qC^{[1]}_{\alpha,\beta,f}(r,Q_j)+d\,E(r)+S_{\alpha,\beta,Q}(r)+O(1).
\]
Since $S_{\alpha,\beta,P}(r)\ge-O(1)$ $(P\in\mathcal Q)$, this gives the lemma with $M=dM_0$.
\end{proof}

The following lemma extends \cite[Lemma~4.3]{Zheng15} and \cite[Lemma~5.3]{QGrowth} to
moving hypersurfaces.

\begin{lemma}\label{lem:CN}
Let $Q$ be a moving hypersurface with $Q(\tilde{f})\not\equiv0$, and let $\delta$ be a
positive integer or $\delta=+\infty$. Put $\omega=\pi/(\beta-\alpha)$ and
$N(t)=N^{[\delta]}_{\alpha,\beta,f}(t,Q)$. Then
\[
  r^\omega C^{[\delta]}_{\alpha,\beta,f}(r,Q)\le4\omega N(r)
  +2\omega^2r^\omega\int_1^r\frac{N(t)}{t^{1+\omega}}\,dt\qquad(r>1).
\]
\end{lemma}

\begin{proof}
Let $n(t)=n^{[\delta]}_{\alpha,\beta}(t)$ be the counting function of the zeros of
$Q(\tilde{f})$ in $\Omega_{\alpha,\beta}$, truncated to level $\delta$. Zeros on the rays
$\arg z=\alpha,\beta$ do not contribute to $C^{[\delta]}_{\alpha,\beta,f}(r,Q)$. Since
$\sin\omega(\varphi_n-\alpha)\le1$, integration by parts gives
\[
\begin{aligned}
  C^{[\delta]}_{\alpha,\beta,f}(r,Q)
  &\le2\int_1^r\Big(\frac1{t^\omega}-\frac{t^\omega}{r^{2\omega}}\Big)dn(t)
  =2\omega\int_1^rn(t)\Big(\frac1{t^{\omega+1}}+\frac{t^{\omega-1}}{r^{2\omega}}\Big)dt\\
  &=2\omega\int_1^r\Big(\frac1{t^\omega}+\frac{t^\omega}{r^{2\omega}}\Big)dN(t)
  \le\frac{4\omega N(r)}{r^\omega}+2\omega^2\int_1^r\frac{N(t)}{t^{1+\omega}}\,dt .
\end{aligned}
\]
Multiplying both sides by $r^\omega$, we obtain the lemma.
\end{proof}
\section{Proofs and examples}\label{sec:proofs}
\subsection*{Proof of Theorem~\ref{thm:main}}
In Theorem~\ref{thm:main} the hypersurfaces are slow on $\mathbb C$, while
Lemma~\ref{lem:Bbound} contains the angular characteristics $S_{\alpha,\beta,P}$. The next
two lemmas compare angular characteristics with Cartan characteristics at strong P\'olya
peaks. The first one bounds the angular characteristic by the Cartan characteristic.

\begin{lemma}\label{lem:AS}
Let $g:\mathbb C\to\mathbb P^M(\mathbb C)$ be a holomorphic curve, and let
$0<\beta-\alpha\le2\pi$, $\omega=\pi/(\beta-\alpha)$. Then for $r>1$,
\[
  r^\omega S_{\alpha,\beta,g}(r)\le2T_g(er)+2\omega r^\omega\int_1^r\frac{T_g(et)}{t^{\omega+1}}\,dt
  +O(r^\omega).
\]
In particular, $S_{\alpha,\beta,g}(r)\le4T_g(er)+O(1)$.
\end{lemma}

\begin{proof}
Let $\tilde g$ be a reduced representation of $g$. Since $\|\tilde g\|>0$ on $\mathbb C$,
$u=\log\|\tilde g\|$ is a smooth subharmonic function. Put
$d\mu=\frac{1}{2\pi}\Delta u\,dx\,dy\ge 0$ and $A(t)=\mu(\{|z|<t\})$. By Green's formula,
\[
r\frac{d}{dr}\,\frac{1}{2\pi}\int_0^{2\pi}u(re^{i\theta})\,d\theta
=\frac{1}{2\pi}\int_{|z|=r}\frac{\partial u}{\partial n}\,ds
=\frac{1}{2\pi}\iint_{|z|<r}\Delta u\,dx\,dy=A(r).
\]
Dividing by $r$ and integrating from $0$ to $r$, we obtain 
$$T_g(r)=\int_0^r A(t)t^{-1}\,dt.$$
Since $A$ is nondecreasing, we have
$$A(t)\le\int_t^{et}A(s)s^{-1}\,ds=T_g(et)-T_g(t)\le T_g(et).$$

Let $D_r=\{z\in\Omega_{\alpha,\beta}:1<|z|<r\}$ and
\[
  w_r(\rho e^{i\varphi})=\big(\rho^{-\omega}-\rho^{\omega}r^{-2\omega}\big)\sin\omega(\varphi-\alpha),
  \qquad \alpha\le\varphi\le\beta,\ 1\le\rho\le r .
\]
With $\zeta=(ze^{-i\alpha})^{\omega}$ we have $w_r=-\operatorname{Im}(\zeta^{-1}+\zeta r^{-2\omega})$,
so $w_r$ is harmonic on $D_r$ and smooth up to $\partial D_r$.
Since $0\le\sin\omega(\varphi-\alpha)\le1$ and
$0\le\rho^{-\omega}-\rho^{\omega}r^{-2\omega}\le\rho^{-\omega}$, we have
$0\le w_r(z)\le|z|^{-\omega}$ on $D_r$. Moreover, $w_r=0$ on the rays $\arg z=\alpha,\beta$
and on $|z|=r$.

Since $\Delta w_r=0$, the Green formula gives
\[
  \iint_{D_r}w_r\Delta u\,dx\,dy
  =\int_{\partial D_r}\Big(w_r\frac{\partial u}{\partial n}-u\frac{\partial w_r}{\partial n}\Big)ds,
\]
where $n$ is the outward normal. We compute the four parts of $\partial D_r$.

On the rays and on $|z|=r$ we have $w_r=0$, so only $-u\,\partial w_r/\partial n$ remains.
On $\arg z=\beta$ we have $\partial/\partial n=\rho^{-1}\partial/\partial\varphi$, and on
$\arg z=\alpha$ we have $\partial/\partial n=-\rho^{-1}\partial/\partial\varphi$. Since
$\cos\omega(\beta-\alpha)=-1$ and $\cos 0=1$, in both cases
$\partial w_r/\partial n=-\omega\rho^{-1}(\rho^{-\omega}-\rho^{\omega}r^{-2\omega})$.
Hence the two rays contribute
\[
  \omega\int_1^r\Big(\frac{1}{\rho^{\omega}}-\frac{\rho^{\omega}}{r^{2\omega}}\Big)
  \big[u(\rho e^{i\alpha})+u(\rho e^{i\beta})\big]\frac{d\rho}{\rho}=\pi A_{\alpha,\beta,g}(r).
\]
On $|z|=r$ we have $\partial/\partial n=\partial/\partial\rho$, $ds=r\,d\varphi$ and
$\partial w_r/\partial\rho=-2\omega r^{-\omega-1}\sin\omega(\varphi-\alpha)$. Hence this arc contributes
\[
  \frac{2\omega}{r^{\omega}}\int_\alpha^\beta u(re^{i\varphi})\sin\omega(\varphi-\alpha)\,d\varphi
  =\pi B_{\alpha,\beta,g}(r).
\]
On $|z|=1$ we have $\partial/\partial n=-\partial/\partial\rho$, $ds=d\varphi$,
$w_r=(1-r^{-2\omega})\sin\omega(\varphi-\alpha)$ and
$-\partial w_r/\partial\rho=\omega(1+r^{-2\omega})\sin\omega(\varphi-\alpha)$.
Hence this arc contributes
\[
  I(r)=-\int_\alpha^\beta\Big[(1-r^{-2\omega})\frac{\partial u}{\partial\rho}(e^{i\varphi})
  +\omega(1+r^{-2\omega})u(e^{i\varphi})\Big]\sin\omega(\varphi-\alpha)\,d\varphi .
\]
Adding the four contributions, we obtain
\[
  \iint_{D_r}w_r\Delta u\,dx\,dy=\pi S_{\alpha,\beta,g}(r)+I(r).
\]
Since $0\le1-r^{-2\omega}\le1$ and $1\le1+r^{-2\omega}\le2$,
\[
  |I(r)|\le(\beta-\alpha)\Big(\max_{|z|=1}\Big|\frac{\partial u}{\partial\rho}\Big|
  +2\omega\max_{|z|=1}|u|\Big),
\]
so $I(r)=O(1)$.

Hence, dividing by $\pi$ and recalling $d\mu=\frac{1}{2\pi}\Delta u\,dx\,dy$, we get
$$S_{\alpha,\beta,g}(r)=2\iint_{D_r}w_r\,d\mu+O(1).$$
Since $0\le w_r(z)\le|z|^{-\omega}$, $\mu\ge0$ and $D_r\subset\{1<|z|<r\}$, we have
\[
  S_{\alpha,\beta,g}(r)\le 2\iint_{1<|z|<r}|z|^{-\omega}\,d\mu+O(1)
  =2\int_1^r t^{-\omega}\,dA(t)+O(1).
\]
Integrating by parts and dropping the term $-2A(1)\le0$, we get
\[
  S_{\alpha,\beta,g}(r)\le\frac{2A(r)}{r^{\omega}}
  +2\omega\int_1^r\frac{A(t)}{t^{\omega+1}}\,dt+O(1).
\]
Using $A(t)\le T_g(et)$, we obtain
\[
  r^\omega S_{\alpha,\beta,g}(r)\le2T_g(er)+2\omega r^\omega\int_1^r\frac{T_g(et)}{t^{\omega+1}}\,dt
  +O(r^\omega).
\]
Since $T_g$ is
nonnegative and nondecreasing, $r^{-\omega}\le1$ and $\omega\int_1^\infty t^{-\omega-1}\,dt=1$, we deduce that $S_{\alpha,\beta,g}(r)\le4T_g(er)+O(1)$.
\end{proof}

The second lemma collects the estimates at strong P\'olya peaks.
Parts (a) and (d) are standard consequences of (2.6). Part (b) is used for the term
$\varepsilon S_{\alpha,\beta,f}$ coming from the second main theorem for hypersurfaces,
and part (c) for the terms coming from the moving hypersurfaces in Theorem~\ref{thm:SMT}.

\begin{lemma}\label{lem:peakS}
Let $f:\mathbb C\to\mathbb P^N(\mathbb C)$ be a nonconstant holomorphic curve, and let $\{r_m\}$
be a sequence of strong P\'olya peaks of order $\sigma'\in(0,\infty)$ of $T_f$. Let
$0<\omega<\sigma'$, and let $\Omega_{\alpha,\beta}$ be an angle with $\pi/(\beta-\alpha)=\omega$.
Then there are constants $K_1,K_2>0$ such that the following assertions hold for all large $m$.
\begin{itemize}
\item[(a)] $T_f(2er_m)\le K_2T_f(r_m)$,
  $\ r_m^\omega\int_1^{2er_m}T_f(t)t^{-\omega-1}dt\le K_2T_f(r_m)$, and\\
  $r_m^\omega(\log T_f(r_m)+\log r_m)=o(T_f(r_m))$.
\item[(b)] $r_m^\omega S_{\alpha,\beta,f}(r_m)\le K_1T_f(r_m)$.
\item[(c)] If $P$ is a moving hypersurface which is slow with respect to $f$, then
  $r_m^\omega S_{\alpha,\beta,P}(r_m)=o(T_f(r_m))$ and
  $\log^+T_P(er_m)=O(\log T_f(r_m))$.
\item[(d)] If $N:[1,\infty)\to[0,\infty)$ is nondecreasing and $N(t)=o(T_f(t))$ as
  $t\to\infty$, then \\$N(r_m)+r_m^\omega\int_1^{r_m}N(t)t^{-\omega-1}dt=o(T_f(r_m))$.
\end{itemize}
\end{lemma}

\begin{proof}
Since $\{r_m\}$ is a sequence of strong P\'olya peaks of order $\sigma'$, by (2.6) there are a
constant $K_0>0$ and sequences $\varepsilon'_m\to0$, $r''_m/r_m\to\infty$ such that
\begin{equation}\label{eq:strong_1}
  \frac{T_f(t)}{t^{\sigma'-\varepsilon'_m}}\le K_0\,\frac{T_f(r_m)}{r_m^{\sigma'-\varepsilon'_m}}
  \qquad(1\le t\le r''_m).
\end{equation}
The constants $K_1,K_2$ below depend only on $\sigma'$, $\omega$ and $K_0$.

Discarding finitely many $m$, we may assume that $2er_m\le r_m''$, $\varepsilon_m\le1$ and
$\sigma'-\varepsilon_m'-\omega\ge(\sigma'-\omega)/2$.
\begin{itemize}
\item[(a)] Fix $\eta\in(0,\sigma'-\omega)$, and let $m$ be so large that $r_m'\le r_m$,
$2er_m\le r_m''$, $\varepsilon_m\le1$ and $\varepsilon_m'\le\eta/2$.
For $r_m\le t\le2er_m$, the definition of P\'olya peaks gives
$T_f(t)\le(1+\varepsilon_m)(t/r_m)^{\sigma'}T_f(r_m)\le2(2e)^{\sigma'}T_f(r_m)$.
Hence $T_f(2er_m)\le2(2e)^{\sigma'}T_f(r_m)$ and
\[
  r_m^\omega\int_{r_m}^{2er_m}\frac{T_f(t)}{t^{\omega+1}}\,dt
  \le2(2e)^{\sigma'}T_f(r_m)\,r_m^\omega\int_{r_m}^{\infty}t^{-\omega-1}dt
  =\frac{2(2e)^{\sigma'}}{\omega}T_f(r_m).
\]
For $1\le t\le r_m$, \eqref{eq:strong_1} gives
$T_f(t)\le K_0(t/r_m)^{\sigma'-\varepsilon_m'}T_f(r_m)$. Since
$a_m:=\sigma'-\varepsilon_m'-\omega\ge(\sigma'-\omega)/2$, we get
\[
  r_m^\omega\int_1^{r_m}\frac{T_f(t)}{t^{\omega+1}}\,dt
  \le K_0T_f(r_m)\,r_m^{-a_m}\int_1^{r_m}t^{a_m-1}dt
  \le\frac{K_0}{a_m}T_f(r_m)\le\frac{2K_0}{\sigma'-\omega}T_f(r_m).
\]
Adding the two estimates, we obtain the first two inequalities in (a) with
$K_2=2(2e)^{\sigma'}(1+\omega^{-1})+2K_0/(\sigma'-\omega)$.

Moreover, \eqref{eq:strong_1} with $t=1$ gives
$T_f(r_m)\ge K_0^{-1}T_f(1)r_m^{\sigma'-\varepsilon_m'}$, and $T_f(1)>0$ since $f$ is
nonconstant. Since $\varepsilon_m'\le\eta/2$ and $r_m\to\infty$, we have
$T_f(r_m)\ge r_m^{\sigma'-\eta}$ for large $m$. Thus $T_f(r_m)\to\infty$ and
$r_m\le T_f(r_m)^{1/(\sigma'-\eta)}$, so
\[
  r_m^\omega(\log T_f(r_m)+\log r_m)
  \le\Big(1+\frac1{\sigma'-\eta}\Big)T_f(r_m)^{\omega/(\sigma'-\eta)}\log T_f(r_m)
  =o(T_f(r_m)),
\]
since $\omega/(\sigma'-\eta)<1$.

\item[(b)] By Lemma~\ref{lem:AS} and (a), we see that
\begin{align*}
  r_m^\omega S_{\alpha,\beta,f}(r_m)
  &\le 2T_f(er_m)
  +2\omega e^\omega r_m^\omega\int_e^{er_m}\frac{T_f(s)}{s^{\omega+1}}\,ds+O(r_m^\omega)\\
  &\le(2+2\omega e^\omega)K_2T_f(r_m)+O(r_m^\omega).
\end{align*}
Since $r_m^\omega=o(T_f(r_m))$ by (a), (b) holds with $K_1=(2+2\omega e^\omega)K_2+1$.

\item[(c)] Since $P$ is slow with respect to $f$, there is a set $E_0$ of finite measure
$\ell_0$ such that $T_P(t)=o(T_f(t))$ as $t\to\infty$, $t\notin E_0$. Let $\theta>0$, and choose
$s_1>\ell_0$ such that $T_P(t)\le\theta T_f(t)$ for $t\ge s_1$, $t\notin E_0$.
For $s\ge s_1$, the interval $[s,2s]$ has length $s>\ell_0$, so it contains a point
$s^*\notin E_0$. Since $T_P$ and $T_f$ are nondecreasing,
$T_P(s)\le T_P(s^*)\le\theta T_f(s^*)\le\theta T_f(2s)$. Therefore
\[
  T_P(s)\le\theta T_f(2s)+T_P(s_1)\qquad(s\ge1).
\]
By Lemma~\ref{lem:AS} applied to $P$ and the substitution $s=2et$, we obtain
\begin{align*}
  r_m^\omega S_{\alpha,\beta,P}(r_m)
  &\le 2T_P(er_m)+2\omega r_m^\omega\int_1^{r_m}\frac{T_P(et)}{t^{\omega+1}}\,dt+O(r_m^\omega)\\
  &\le 2\theta T_f(2er_m)
  +2\omega\theta(2e)^\omega r_m^\omega\int_1^{2er_m}\frac{T_f(s)}{s^{\omega+1}}\,ds
  +O_\theta(r_m^\omega).
\end{align*}
By (a), the right-hand side is at most
$\theta\big(2+2\omega(2e)^\omega\big)K_2T_f(r_m)+O_\theta(r_m^\omega)$.
Since $\theta$ is arbitrary, $r_m^\omega=o(T_f(r_m))$ by (a), and $S_{\alpha,\beta,P}\ge-O(1)$,
the first assertion follows. For the second one, take $\theta=1$. Then (a) gives
$T_P(er_m)\le T_f(2er_m)+T_P(s_1)\le K_2T_f(r_m)+T_P(s_1)$, and hence
$\log^+T_P(er_m)=O(\log T_f(r_m))$.

\item[(d)] Let $\theta>0$. Since $N$ is nondecreasing, $N(t)=o(T_f(t))$ and $T_f\ge0$, there is
$C_\theta>0$ such that $N(t)\le\theta T_f(t)+C_\theta$ for $t\ge1$. By the second inequality
in (a),
\[
  N(r_m)+r_m^\omega\int_1^{r_m}\frac{N(t)}{t^{\omega+1}}\,dt
  \le\theta(1+K_2)T_f(r_m)+C_\theta(1+r_m^\omega/\omega).
\]
Since $\theta$ is arbitrary and $r_m^\omega=o(T_f(r_m))$, (d) follows.

\end{itemize}
\end{proof}

\noindent
{\itshape Proof of Theorem~\ref{thm:main}.}
We follow the proof of \cite[Theorem~4.2]{Zheng15}; see also the proof of
\cite[Theorem~1.2]{QGrowth}. The lower bound for $T_f$ at P\'olya peaks comes from
Theorem~\ref{thm:TW}, and the upper bound from Lemmas~\ref{lem:Bbound}, \ref{lem:CN}
and~\ref{lem:peakS}.

Since $f$ is algebraically nondegenerate over
$\mathcal K_{\mathcal Q}$, we have $P(\tilde{f})\not\equiv0$ for all $P\in\mathcal Q$.

Until the end of Step~5 we assume that $\beta_j-\alpha_j<2\pi$ for all $j$. The remaining
case is treated in Step~6. We fix $\varepsilon_0>0$ such that
$\beta_j-\alpha_j+2\varepsilon_0<2\pi$ for all $j$. The error terms $R_{\alpha_j,\beta_j}$ are
taken on the angles $\Omega_{\alpha_j-\varepsilon_0,\beta_j+\varepsilon_0}$.

Suppose that $\lambda:=\lambda(f)>\omega(D)$. If $\tau>\omega(D)$, then $\sigma=\tau$ and we
put $\sigma'=\tau$. If $\tau\le\omega(D)$, then $\sigma=\omega(D)<\lambda$, and we choose
$\sigma'\in(\omega(D),\lambda)$ so close to $\omega(D)$ that the gap condition holds with
$\sigma'$ instead of $\sigma$. In both cases,
\begin{equation}\label{eq:sigmap}
  \tau\le\sigma'\le\lambda,\qquad\omega(D)<\sigma'<\infty,\qquad
  \sum_{j=1}^p(\alpha_{j+1}-\beta_j)<\frac4{\sigma'}\arcsin\sqrt{\frac\delta2}.
\end{equation}

For $\ell\in\mathbb N$, we apply
Lemma~\ref{lem:Bbound} with $\varepsilon=1/\ell$ to the angles $\Omega_{\alpha_j,\beta_j}$
$(1\le j\le p)$. We obtain constants $M_\ell,K_\ell'>0$ and a set $E_\ell\subset[1,\infty)$ of
finite linear measure such that the inequality of Lemma~\ref{lem:Bbound} holds for all
$r\notin E_\ell$ and all $j$. Choose $t_\ell$ with
$\operatorname{meas}(E_\ell\cap[t_\ell,\infty))\le2^{-\ell}$, and put
$E=\bigcup_\ell(E_\ell\cap[t_\ell,\infty))$. Then $E$ has finite linear measure, hence finite
logarithmic measure. By \eqref{eq:sigmap} and Lemma~\ref{lem:existpeaks}(b), there is a
sequence $\{r_m\}$ of strong P\'olya peaks of order $\sigma'$ of $T_f$ outside $E$. Thus, for
every $\ell$, the inequality of Lemma~\ref{lem:Bbound} with $\varepsilon=1/\ell$ holds at
$r=r_m$ for all $m$ with $r_m\ge t_\ell$.

Put $d=\deg Q$. Since $\lambda>\omega(D)>0$, by
\eqref{eq:sigmap} and Theorem~\ref{thm:TW}, there are $K>0$ and $m_0$ such that
\begin{equation}\label{eq:mainlow}
  d\,T_f(r_m)\le K\,W^\circ(r_m,D,Q,f)\qquad(m\ge m_0).
\end{equation}
Since $\omega_j\le\omega(D)<\sigma'$, Lemma~\ref{lem:peakS} applies to each
$\Omega_{\alpha_j,\beta_j}$. Let $K_1^{(j)}$ be the constant in Lemma~\ref{lem:peakS}(b) for
$\Omega_{\alpha_j,\beta_j}$, and put $K_1=\max_{1\le j\le p}K_1^{(j)}$. By the proof of
Lemma~\ref{lem:peakS}, $K_1^{(j)}$ depends only on $\sigma'$, $\omega_j$ and $K_0$. Hence $K$ and
$K_1$ do not depend on $\ell$. We fix $\ell$ with $KK_1\le\ell/2$.

Fix $j$, and put $\omega=\omega_j$ and
$N_j(t)=\sum_{k=0}^qN^{[1]}_{\alpha_j,\beta_j,f}(t,Q_k)$. By Lemma~\ref{lem:Bbound} with
$\varepsilon=1/\ell$, for large $m$,
\[
\begin{aligned}
  r_m^\omega B^\circ_{\alpha_j,\beta_j,f}(r_m,Q)\le\ &\frac d\ell\,r_m^\omega S_{\alpha_j,\beta_j,f}(r_m)
  +M_\ell\sum_{k=0}^qr_m^\omega C^{[1]}_{\alpha_j,\beta_j,f}(r_m,Q_k)\\
  &+r_m^\omega\big(R_{\alpha_j,\beta_j}(r_m,f)+R_{\alpha_j,\beta_j}(r_m,\mathcal Q)\big)
  +K_\ell'\sum_{P\in\mathcal Q}r_m^\omega S_{\alpha_j,\beta_j,P}(r_m).
\end{aligned}
\]
We estimate the four terms in the right side.
\begin{itemize}
\item[(i)] By Lemma~\ref{lem:peakS}(b), the first term is at most $\dfrac d\ell K_1T_f(r_m)$.
\item[(ii)] By Lemma~\ref{lem:CN} with $\delta=1$,
  $\sum_kr_m^\omega C^{[1]}_{\alpha_j,\beta_j,f}(r_m,Q_k)\le4\omega N_j(r_m)
  +2\omega^2r_m^\omega\int_1^{r_m}N_j(t)t^{-\omega-1}dt$. By the assumption
  $N_j(t)=o(T_f(t))$ and Lemma~\ref{lem:peakS}(d), this is $o(T_f(r_m))$.
\item[(iii)] By Lemma~\ref{lem:AS} on $\Omega_{\alpha_j-\varepsilon_0,\beta_j+\varepsilon_0}$,
  $S_{\alpha_j-\varepsilon_0,\beta_j+\varepsilon_0,g}(r)\le4T_g(er)+O(1)$ for $g=f$ and
  $g\in\mathcal Q$. Hence, by Lemma~\ref{lem:peakS}(a),(c),
  $R_{\alpha_j,\beta_j}(r_m,f)+R_{\alpha_j,\beta_j}(r_m,\mathcal Q)=O(\log T_f(r_m)+\log r_m)$.
  By Lemma~\ref{lem:peakS}(a), the third term is $o(T_f(r_m))$.
\item[(iv)] By Lemma~\ref{lem:peakS}(c), the last term is $o(T_f(r_m))$.
\end{itemize}
Therefore $r_m^{\omega_j}B^\circ_{\alpha_j,\beta_j,f}(r_m,Q)\le\frac d\ell K_1T_f(r_m)+o(T_f(r_m))$
for every $j$, i.e.
\begin{equation}\label{eq:mainup}
  W^\circ(r_m,D,Q,f)\le\frac d\ell K_1T_f(r_m)+o(T_f(r_m)).
\end{equation}

By \eqref{eq:mainlow}, \eqref{eq:mainup} and $KK_1\le\ell/2$,
\[
  d\,T_f(r_m)\le\frac d2T_f(r_m)+o(T_f(r_m)).
\]
This is impossible, since $T_f(r_m)\to\infty$. Hence $\lambda(f)\le\omega(D)$ when
$\beta_j-\alpha_j<2\pi$ for all $j$.

\emph{Step 6 (The case $\beta_1-\alpha_1=2\pi$).} Assume that $\beta_j-\alpha_j=2\pi$ for some
$j$. Then $p=1$ and $\beta_1-\alpha_1=2\pi$, so that $\omega(D)=1/2$. For $0<\eta<\pi$, put
$D_\eta=D(\alpha_1+\eta,\beta_1)$. Then 
$$\beta_1-(\alpha_1+\eta)=2\pi-\eta<2\pi, \omega(D_\eta)=\pi/(2\pi-\eta)\le1, \text{ the gap of }  D_\eta \text{ is }\eta.$$
Since
$\Omega_{\alpha_1+\eta,\beta_1}\subset\Omega_{\alpha_1,\beta_1}$, the counting assumption
for $D_\eta$ follows from that for $D$. Put
$$\sigma_\eta=\max\{\omega(D_\eta),\tau\}\le\max\{1,\tau\}.$$ Since $\delta>0$, we have
$\eta<\dfrac4{\sigma_\eta}\arcsin\sqrt{\delta/2}$ for small $\eta$. Thus, for small $\eta$,
$D_\eta$ satisfies the assumptions of the theorem. By Steps~1--5 applied to $D_\eta$, we get
$\lambda(f)\le\pi/(2\pi-\eta)$. Letting $\eta\to0$, we obtain $\lambda(f)\le1/2=\omega(D)$.
\hspace*{\fill}~\QED\par\medskip
\subsection*{Proofs of Corollaries}
\noindent
{\itshape Proof of Corollary~\ref{cor:subgeneral}.}
Since $n\ge1$ and $l\ge n$, we have $(l-n+1)(n+1)\ge(l+1)$. Hence $q+1\ge l+1$, and
$\mathcal Q$ has $q+2\ge l+2$ elements. Since $\mathcal Q$ is in $l$-subgeneral position with
respect to $V$, \cite[Remark~3.7]{QuangJGA} gives $\Delta_{\mathcal Q,V}\le l-n+1$. Hence
$q+1\ge(l-n+1)(n+1)\ge\Delta_{\mathcal Q,V}(n+1)$, and Theorem~\ref{thm:main} applies.

Assume now that $q=n$ and that $Q,Q_0,\dots,Q_n$ are in general position with respect to $V$.
By definition, $\mathcal Q$ is in $n$-subgeneral position with respect to $V$. Since
$(l-n+1)(n+1)=n+1=q+1$ for $l=n$, the first part applies.
\hspace*{\fill}~\QED\par\medskip

\noindent
{\itshape Proof of Corollary~\ref{cor:rays}.}
If $\lambda(f)=0$, there is nothing to prove. Assume $\lambda(f)>0$. Then $f$ is not
rational, so $\log r=o(T_f(r))$. Put $\alpha_j=\theta_j$ and $\beta_j=\theta_{j+1}$
$(1\le j\le p)$, and let $D=D(\alpha_1,\beta_1,\dots,\alpha_p,\beta_p)$. Then
$\alpha_{j+1}-\beta_j=0$ for all $j$, so the gap condition of Theorem~\ref{thm:main} holds,
and
\[
  \omega(D)=\frac{\pi}{\min_j(\theta_{j+1}-\theta_j)} .
\]
Each open angle $\Omega_{\alpha_j,\beta_j}$ contains only finitely many zeros of
$Q_0(\tilde{f}),\dots,Q_q(\tilde{f})$.\\ Hence
$\sum_kN^{[1]}_{\alpha_j,\beta_j,f}(r,Q_k)=O(\log r)=o(T_f(r))$. By Theorem~\ref{thm:main},
$\lambda(f)\le\omega(D)$.
\hspace*{\fill}~\QED\par\medskip

\noindent
{\itshape Proof of Corollary~\ref{cor:sector}.}
Since $w<\pi$, $D=D(\theta_0-w,\theta_0+w)$ is a ray system with $p=1$. Since
$w>\pi/(2\tau)$, we have $\omega(D)=\pi/(2w)<\tau$. Hence $\sigma=\max\{\omega(D),\tau\}=\tau$.
Since $w>\pi-\frac2\tau\arcsin\sqrt{\delta/2}$, we have
\[
  \alpha_2-\beta_1=2\pi-2w<\frac4\tau\arcsin\sqrt{\frac\delta2}
  =\frac4\sigma\arcsin\sqrt{\frac\delta2}.
\]
Suppose that each $Q_k(\tilde f)$ $(0\le k\le q)$ has only finitely many zeros in
$\Omega_{\theta_0-w,\theta_0+w}$. Since $\tau>0$, we have $\log r=o(T_f(r))$. Hence
$\sum_{k=0}^qN^{[1]}_{\theta_0-w,\theta_0+w,f}(r,Q_k)=O(\log r)=o(T_f(r))$. By
Theorem~\ref{thm:main}, $\lambda(f)\le\omega(D)<\tau\le\lambda(f)$, a contradiction.
\hspace*{\fill}~\QED\par\medskip

\subsection*{Some examples}

In the examples below, $D$ is the ray system consisting of the two half-planes
$\Omega_{-\pi/2,\pi/2}$ and $\Omega_{\pi/2,3\pi/2}$. Thus all gaps are zero and
$\omega(D)=1$. All hypersurfaces are fixed, so they are slow with respect to every
nonconstant curve.

\begin{example}[Sharpness]\label{ex:sharp}{\rm
Let $V=\mathbb P^1(\mathbb C)$ and $f=(1:e^z):\mathbb C\to V$. Then $T_f(r)=r/\pi+O(1)$, so
$\lambda(f)=\tau=1$. Since $e^z$ is transcendental, $f$ is algebraically nondegenerate over
$\mathbb C=\mathcal K_{\mathcal Q}$. Let $Q=x_1$, $Q_0=x_0$ and $Q_1=x_1-x_0$. These are three
distinct points of $\mathbb P^1(\mathbb C)$, so $\Delta_{\mathcal Q,V}=1$ and
$q+1=2=\Delta_{\mathcal Q,V}(n+1)$. Since $Q(\tilde f)=e^z$ has no zeros, $\delta_f(Q)=1$. The
function $Q_0(\tilde f)=1$ has no zeros, and the zeros of $Q_1(\tilde f)=e^z-1$ are the points
$2\pi ik$ $(k\in\mathbb Z)$, which lie on the imaginary axis. Hence all counting functions in
the open half-planes vanish. Theorem~\ref{thm:main} (or Corollary~\ref{cor:rays}) gives
$\lambda(f)\le1=\omega(D)$, and equality holds. Thus the bound in Theorem~\ref{thm:main}
cannot be improved in general.
}
\end{example}

\begin{example}[The number of hypersurfaces]\label{ex:targets}{\rm
The condition $q+1\ge\Delta_{\mathcal Q,V}(n+1)$ in Theorem~\ref{thm:main} cannot be
replaced by $q+1\ge\Delta_{\mathcal Q,V}(n+1)-1$. Let $V=\mathbb P^1(\mathbb C)$,
$f=(1:e^{z^2}):\mathbb C\to V$, $Q=x_1$ and $Q_0=x_0$, so that $q=0$. Then
$T_f(r)=r^2/\pi+O(1)$, so $\lambda(f)=\tau=2$. Since $e^{z^2}$ is transcendental, $f$ is
algebraically nondegenerate over $\mathbb C=\mathcal K_{\mathcal Q}$. The points $Q^*$ and
$Q_0^*$ are distinct, so $\Delta_{\mathcal Q,V}=1$ and $q+1=1=\Delta_{\mathcal Q,V}(n+1)-1$.
The functions $Q(\tilde f)=e^{z^2}$ and $Q_0(\tilde f)=1$ have no zeros. Hence
$\delta_f(Q)=1$, and the counting functions of $Q_0$ vanish. Moreover,
$\sigma=\max\{1,2\}=2$ and $\frac4\sigma\arcsin\sqrt{1/2}=\frac\pi2>0$, so the gap condition
holds. Nevertheless $\lambda(f)=2>1=\omega(D)$.
}
\end{example}

\begin{example}[Algebraic nondegeneracy]\label{ex:nondeg}{\rm
The assumption that $f$ is algebraically nondegenerate over $\mathcal K_{\mathcal Q}$ in
Theorem~\ref{thm:main} cannot be dropped. Let $V=\mathbb P^2(\mathbb C)$,
$f=(1:e^{z^2}:0):\mathbb C\to V$, and
\[
  Q=x_1,\quad Q_0=x_1+x_2,\quad Q_1=x_0,\quad Q_2=x_0+x_2 .
\]
Any three of these lines have no common point, so they are in general position. Hence
$\Delta_{\mathcal Q,V}=1$ and $q+1=3=\Delta_{\mathcal Q,V}(n+1)$. Since
$Q(\tilde f)=Q_0(\tilde f)=e^{z^2}$ and $Q_1(\tilde f)=Q_2(\tilde f)=1$ have no zeros, we have
$\delta_f(Q)=1$, and the counting functions of $Q_0,Q_1,Q_2$ vanish. As in
Example~\ref{ex:targets}, $T_f(r)=r^2/\pi+O(1)$, so $\tau=\lambda(f)=2$, $\sigma=2$, and the gap
condition holds. Nevertheless $\lambda(f)=2>1=\omega(D)$. Here $f$ is algebraically
degenerate, since $x_2(\tilde f)\equiv0$. On the line $\{x_2=0\}$, which contains
$f(\mathbb C)$, $Q$ and $Q_0$ meet at $(1:0:0)$, and $Q_1$ and $Q_2$ meet at $(0:1:0)$. Thus,
on this line, the four lines give only two distinct points.
}
\end{example}



\begin{thebibliography}{99}

\bibitem{Baernstein73}
A. Baernstein II, \emph{Proof of Edrei's spread conjecture},
Proc. London Math. Soc. \textbf{3}(26) (1973), 418--434. https://doi.org/10.1112/plms/s3-26.3.418

\bibitem{Baernstein74}
A. Baernstein II, \emph{Integral means, univalent functions and circular symmetrization},
Acta Math. \textbf{133} (1974), 139--169. https://doi.org/10.1007/BF02392144

\bibitem{DrasinHayman84}
D. Drasin and W. K. Hayman, \emph{Value distribution of functions meromorphic in an angle},
Proc. London Math. Soc. \textbf{3}(48) (1984), 319--340. https://doi.org/10.1112/plms/s3-48.2.319

\bibitem{Edrei55}
A. Edrei, \emph{Meromorphic functions with three radially distributed values},
Trans. Amer. Math. Soc. \textbf{78}(2) (1955), 276--293. https://doi.org/10.1090/S0002-9947-1955-0067982-9

\bibitem{Edrei65}
A. Edrei, \emph{Sums of deficiencies of meromorphic functions},
J. Analyse Math. \textbf{14} (1965), 79--107. https://doi.org/10.1007/BF02806380

\bibitem{Edrei67}
A. Edrei, \emph{Sums of deficiencies of meromorphic functions, II},
J. Analyse Math. \textbf{19} (1967), 53--74. https://doi.org/10.1007/BF02788709

\bibitem{GO}
A. A. Goldberg and I. V. Ostrovskii, \emph{Value Distribution of Meromorphic Functions},
Transl. Math. Monogr. \textbf{236}, Amer. Math. Soc., Providence, RI (2008). https://doi.org/10.1090/mmono/236

\bibitem{HaymanYang82}
W. K. Hayman and L. Yang, \emph{Growth and values of functions regular in an angle},
Proc. London Math. Soc. \textbf{3}(44) (1982), 193--214. https://doi.org/10.1112/plms/s3-44.2.193

\bibitem{Muto76}
H. Mut\=o, \emph{The value distribution of meromorphic functions in an angular domain},
J. London Math. Soc. \textbf{2}(13) (1976), 193--198. https://doi.org/10.1112/jlms/s2-13.2.193

\bibitem{Niino77}
K. Niino, \emph{Spread relation and value distribution in an angular domain of holomorphic
curves}, K\=odai Math. Sem. Rep. \textbf{28} (1977), 361--371. https://doi.org/10.2996/kmj/1138847517

\bibitem{Niino85}
K. Niino, \emph{General defect relations of holomorphic curves},
Trans. Amer. Math. Soc. \textbf{289}(1) (1985), 99--113. https://doi.org/10.1090/S0002-9947-1985-0779054-5

\bibitem{PhuongAn25}
N. V. Phuong and T. T. H. An, \emph{Defect relations for holomorphic curves of finite lower
order intersecting hypersurfaces}, J. Math. Anal. Appl. \textbf{544} (2025), 129086. https://doi.org/10.1016/j.jmaa.2024.129086

\bibitem{QuangJGA}
S. D. Quang, \emph{Meromorphic mappings into projective varieties with arbitrary families
of moving hypersurfaces}, J. Geom. Anal. \textbf{32}(52) (2022). https://doi.org/10.1007/s12220-021-00765-3

\bibitem{QBMS}
S. D. Quang, \emph{Value distribution theory on angular domains for holomorphic mappings
and arbitrary families of moving hypersurfaces}, Bull. Math. Sci. \textbf{13}(2) (2023),
2250008. https://doi.org/10.1142/S1664360722500084

\bibitem{QGrowth}
S. D. Quang, \emph{Growth of holomorphic curves with radially distributed slowly
moving hyperplanes and uniqueness problem}, Anal. Math. \textbf{52} (2026), 587--617. https://doi.org/10.1007/s10476-026-00164-2

\bibitem{Tsuji59}
M. Tsuji, \emph{Potential Theory in Modern Function Theory},
Maruzen, Tokyo (1959).

\bibitem{Zheng04}
J. H. Zheng, \emph{On transcendental meromorphic functions with radially distributed
values}, Sci. China Ser. A \textbf{47}(3) (2004), 401--416. https://doi.org/10.1360/02ys0210

\bibitem{Zheng10}
J. H. Zheng, \emph{Value Distribution of Meromorphic Functions},
Tsinghua University Press, Beijing and Springer-Verlag, Berlin Heidelberg (2010). https://doi.org/10.1007/978-3-642-12909-4

\bibitem{Zheng15}
J. H. Zheng, \emph{Value distribution of holomorphic curves on an angular domain},
Michigan Math. J. \textbf{64}(4) (2015), 849--879. https://doi.org/10.1307/mmj/1447878034

\end{thebibliography}
\end{document}